\documentclass[11pt,reqno]{amsart}
\usepackage[T1]{fontenc}
\usepackage{lmodern}
\usepackage{microtype}
\usepackage[margin=1in]{geometry}
\usepackage{amsmath,amssymb,mathtools}
\usepackage{mathrsfs}
\usepackage{enumitem}
\usepackage{cite}
\usepackage{tikz}
\usepackage{hyperref}
\hypersetup{hidelinks,pdftitle={Globally least-area Seifert surfaces for hyperbolic links},pdfauthor={Thiago de Paiva; Yi Liu; Stefano Nardulli; Paolo Piccione; Jaime Ripoll}}
\numberwithin{equation}{section}
\newtheorem{theorem}{Theorem}[section]
\newtheorem{proposition}[theorem]{Proposition}
\newtheorem{lemma}[theorem]{Lemma}
\newtheorem{corollary}[theorem]{Corollary}
\theoremstyle{definition}
\newtheorem{definition}[theorem]{Definition}
\newtheorem{question}[theorem]{Question}

\newtheorem{example}[theorem]{Example}
\theoremstyle{remark}
\newtheorem{remark}[theorem]{Remark}
\newcommand{\Z}{\mathbb Z}
\newcommand{\R}{\mathbb R}
\newcommand{\Sthree}{S^3}
\newcommand{\Area}{\operatorname{Area}}
\newcommand{\Mass}{\mathbf M}

\newcommand{\cA}{\mathcal A}
\newcommand{\cS}{\mathscr S}
\newcommand{\cF}{\mathscr F}
\newcommand{\cC}{\mathscr C}

\newcommand{\llbr}[1]{[\![#1]\!]}
\newcommand{\PD}{\operatorname{PD}}
\newcommand{\lk}{\operatorname{lk}}
\newcommand{\eps}{\varepsilon}

\setlist[enumerate]{label=\textup{(\arabic*)},leftmargin=*,itemsep=3pt}
\setlist[itemize]{leftmargin=*,itemsep=3pt}
\title[Least-area Seifert surfaces]{Globally least-area Seifert surfaces for hyperbolic links}
\author[T. de Paiva]{Thiago de Paiva}
\address{(Thiago de Paiva) Beijing International Center for Mathematical Research, Peking University, Beijing 100871, China P.R.}
\author[Y. Liu]{Yi Liu}
\address{(Yi Liu) Beijing International Center for Mathematical Research, Peking University, Beijing 100871, China P.R.}
\author[S. Nardulli]{Stefano Nardulli}
\address{(Stefano Nardulli) Universidade Federal do ABC, Centro de Matem\'atica, Computa\c{c}\~ao e Cogni\c{c}\~ao, Avenida dos Estados, 5001, S\~ao Paulo, Brazil}
\email{stefano.nardulli@ufabc.edu.br}
\author[P. Piccione]{Paolo Piccione}
\address{(Paolo Piccione) Institute of Mathematics and Statistics,
University of S\~ao Paulo, 05508-090, S\~ao Paulo--SP, Brazil}
\address{(Paolo Piccione) Department of Mathematics, School of Sciences,
Great Bay University, 523000, Dongguan--GD, China P.R.}
\email{paolo.piccione@usp.br}
\author[J. Ripoll]{Jaime Ripoll}
\address{(Jaime Ripoll) Departamento de Matem\'atica Pura e Aplicada,
Instituto de Matem\'atica e Estat\'istica,
Universidade Federal do Rio Grande do Sul,
Avenida Bento Gon\c{c}alves, 9500,
91501-970, Porto Alegre--RS, Brazil}
\email{jaime.ripoll@ufrgs.br}
\date{}
\subjclass[2020]{Primary 53A10, 57K32; Secondary 49Q05, 49Q15, 57K10}
\keywords{Hyperbolic link, Seifert surface, least area, integral current, cusp, link invariant}

\begin{document}
\begin{abstract}
Let $L$ be a null-homologous oriented link in a closed orientable $3$-manifold $Y$ with complete finite-volume hyperbolic complement. We prove that the hyperbolic area of a Seifert surface attains its minimum over all genera and isotopy classes. Every minimizer has one end of multiplicity one at each cusp and extends to a smooth embedded surface in the marked cusp filling. The minimum $\cA(Y,L)$ is an invariant of the oriented pair. If $\chi_L$ is the maximal Euler characteristic of a Seifert surface without closed components, then $\pi|\chi_L|<\cA(Y,L)\le 2\pi|\chi_L|$, with strict upper bound when a connected maximizing surface is a fiber. For a knot of Seifert genus $g$, every minimizer has genus between $g$ and $2g-1$.

Using the rigidity theorem of Collin, Hauswirth, Mazet, and Rosenberg, we show that a three-component link has minimum $2\pi$ precisely when it bounds an oriented pair of pants, and has minimum greater than $3\pi$ otherwise. For six components the minimum is at least $4\pi$, with equality precisely when the link bounds two disjoint pairs of pants. In that case every minimizer is disconnected. The balanced pretzel knots $P(p,p,p)$, with $p\ge3$ odd, have a unique global minimizer of area $2\pi$.

\end{abstract}
\maketitle

\section{Introduction}
Let $L$ be an oriented link in a closed orientable $3$-manifold $Y$, and suppose its complement $M=Y\setminus L$ admits a complete hyperbolic metric of finite volume. When $L$ is null-homologous, its Seifert surfaces give a natural Plateau problem in $M$. Among all compact oriented embedded surfaces $F\subset Y$ with boundary $L$, how small can the hyperbolic area of $F\setminus L$ be? The boundary lies at infinity in the hyperbolic metric, one component in each cusp. We allow the genus and the number of components of $F$ to vary.

In Euclidean space an area-minimizing integral current spanning a smooth knot is a smooth embedded Seifert surface by the boundary regularity theorem of Hardt and Simon \cite{FedererFleming1960,HardtSimon1979}. Its area depends on the embedding of the knot. Even an unknot can force every spanning surface in its convex hull to have large genus \cite{AlmgrenThurston1977,Hubbard1980}. In a hyperbolic link complement, Mostow--Prasad rigidity \cite{Mostow1973,Prasad1973} determines the metric from the topology of the complement. Once the oriented filling meridians are specified, the least area is therefore a candidate invariant of the pair $(Y,L)$.

Our first result establishes attainment and identifies the boundary of every minimizer. We encode the spanning condition by intersection with the meridians, minimize mass subject to those intersection numbers, and recover a single smooth end in each cusp. The resulting global minimum can be compared with the Euler characteristic of a Seifert surface. This comparison bounds the genera of minimizers and gives exact values for several families of links and knots.

\subsection*{The ideal Plateau problem}
Throughout, $Y$ is a closed, connected, orientable $3$-manifold, and
\[
 L=K_1\cup\cdots\cup K_m\subset Y
\]
is a nonempty oriented link whose complement $M=Y\setminus L$ carries a complete hyperbolic metric of finite volume, normalized to have sectional curvature $-1$. A \emph{smooth Seifert surface} for $L$ is a compact, oriented, smoothly embedded surface $F\subset Y$ with $\partial F=L$ as oriented manifolds and without closed components; for links we allow $F$ to be disconnected. We write $\cF(Y,L)$ for this family. The hyperbolic metric does not extend over $L$, so the area of $F$ always means the hyperbolic area $\Area_M(F\setminus L)$ of its interior, which is finite (Lemma~\ref{lem:smooth-collar-area}).

It is convenient to enlarge the family slightly. An \emph{ideal Seifert surface} is a properly embedded oriented surface in $M$ whose closure in $Y$ is a compact embedded surface with oriented boundary $L$, locally flat along $L$ and without closed components (Definition~\ref{def:admissible}). The interiors of smooth Seifert surfaces form a subfamily $\cS_{\mathrm{sm}}(Y,L)=\{F\setminus L:F\in\cF(Y,L)\}$ of the family $\cS(Y,L)$ of ideal Seifert surfaces, and we set
\begin{equation}\label{eq:area-definition-intro}
 \cA(Y,L)=\inf\{\Area_M(\Sigma):\Sigma\in\cS(Y,L)\},
\end{equation}
with the convention that $\cA(Y,L)=+\infty$ when $\cS(Y,L)$ is empty. Two features make the existence of a minimizer unclear a priori. A minimizing sequence may change its genus indefinitely and leave every isotopy class, so that no topological control survives in the limit; and the boundary condition is imposed at infinite distance, so that a limit, if it exists, might no longer span $L$.

Smoothness along $L$ requires a choice of smooth structure at the cores of the cusps, and the hyperbolic metric provides a natural one. On each cusp we choose affine angular coordinates $\theta,\varphi\in\R/(2\pi\Z)$, with $\varphi$ meridional, and a height $t$ in which the metric reads $dt^2+e^{-2t}h$ with $h$ flat. We fill in the link by means of the map
\begin{equation}\label{eq:filling-intro}
 (\theta,\varphi,t)\longmapsto
 \bigl(\theta,e^{-t}e^{\sqrt{-1}\varphi}\bigr)\in S^1\times(D^2\setminus\{0\}),
\end{equation}
and identify the resulting filled pair with $(Y,L)$ by a diffeomorphism. Smoothness at $L$ always refers to this filling; Remark~\ref{rem:smooth-marking} explains why some such choice is necessary.

\begin{theorem}\label{thm:main}
Let $L=K_1\cup\cdots\cup K_m$ be a nonempty oriented link in a closed, connected, orientable $3$-manifold $Y$, and suppose that $M=Y\setminus L$ carries a complete finite-volume metric of sectional curvature $-1$. Let the smooth structure of $Y$ along $L$ be given by the filling \eqref{eq:filling-intro}. Then the following are equivalent:
\begin{enumerate}
 \item $[K_1]+\cdots+[K_m]=0$ in $H_1(Y;\Z)$;
 \item $L$ bounds a compact smooth oriented embedded Seifert surface;
 \item there is $\Sigma_*\in\cS(Y,L)$ such that
 \begin{equation}\label{eq:main-minimum}
  0<\Area_M(\Sigma_*)=\cA(Y,L)<\infty.
 \end{equation}
\end{enumerate}
Every global minimizer is complete, smooth, properly embedded, two-sided, stable, and of finite topology. It has exactly one annular end of multiplicity one at each component of $L$, no other ends, and no closed components. Its compactification
\[
 F_*=\Sigma_*\cup L
\]
is a compact smooth oriented embedded Seifert surface with $\partial F_*=L$. In particular, it has finite genus on each component, and its number of connected components lies between $1$ and $m$.
\end{theorem}

The equivalence of (1) and (2) is the classical existence criterion for Seifert surfaces. The analytic assertion is the implication from (1) to (3) and the description of every minimizer. Since every minimizer is the interior of a smooth Seifert surface,
\begin{equation}\label{eq:classical-minimum-intro}
 \cA(Y,L)=\min_{F\in\cF(Y,L)}\Area_M(F\setminus L),
\end{equation}
with genus and isotopy class unrestricted. The individual components of $L$ may represent nonzero classes in $H_1(Y;\Z)$. In fact, any prescribed collection of classes with sum zero in a closed orientable $3$-manifold is realized by a link with hyperbolic complement (Remark~\ref{rem:coexistence}). In an integral homology sphere the homological condition is automatic.

\begin{corollary}\label{cor:homology-sphere}
Every oriented hyperbolic link in an integral homology $3$-sphere has a compact smooth Seifert surface whose interior attains the global hyperbolic area minimum. The surface may be disconnected. For a hyperbolic knot, every global minimizer is connected.
\end{corollary}

\subsection*{A link invariant}
Since the hyperbolic metric is determined by the topology, so is the variational problem. By Mostow--Prasad rigidity, a homeomorphism of pairs is homotopic, on the complements, to an isometry. This isometry is affine on the cusp tori, so it extends smoothly across the fillings \eqref{eq:filling-intro} and carries ideal Seifert surfaces to ideal Seifert surfaces.

\begin{theorem}\label{thm:invariance-intro}
For the oriented pairs $(Y,L)$ in Theorem~\ref{thm:main} with $[L]=0$, the number $\cA(Y,L)$ is a positive invariant under orientation-preserving homeomorphisms of pairs preserving the link orientations. The set of abstract topological types of global minimizers is finite and is also an invariant of the pair.
\end{theorem}

The invariant is unchanged when all orientations are reversed and under mirror images; in particular, it does not detect chirality. It does depend, however, on the relative orientations of the components, and hence on more than the complement of the link (Remark~\ref{rem:orientation-dependence}). For a knot in an integral homology sphere, on the other hand, it depends only on the complement (Remark~\ref{rem:further-invariance}).

For links, minimizers may be disconnected (Example~\ref{ex:six-chain}), and connectedness turns out to be a question of attainment rather than of value. Joining components by thin tubes costs arbitrarily little area, so
\begin{equation}\label{eq:connected-intro}
 \inf_{\substack{\Sigma\in\cS(Y,L)\\ \Sigma\text{ connected}}}\Area_M(\Sigma)
 =\cA(Y,L),
\end{equation}
and the infimum on the left is attained exactly when some global minimizer is connected (Proposition~\ref{prop:tubes}). All minimizers are connected if no proper nonempty sublink is null-homologous in $Y$ (Proposition~\ref{prop:homology-connected}) or, for links in $\Sthree$, if the one-variable Alexander polynomial does not vanish (Corollary~\ref{cor:alexander}). For the latter criterion, tubing together the components of a disconnected Seifert surface produces a connected surface with degenerate Seifert form.

\subsection*{Area and topology}
For a null-homologous oriented link $L$, write
\[
 \chi_L=\max\{\chi(F):F\in\cF(Y,L)\}.
\]
Every component of a Seifert surface has negative Euler characteristic in the present setting. The following comparison applies also when every surface realizing $\chi_L$ is disconnected.

\begin{theorem}\label{thm:link-comparison-intro}
Under the hypotheses of Theorem~\ref{thm:main}, assume $[L]=0$. Then
\[
 \pi|\chi_L|<\cA(Y,L)\le 2\pi|\chi_L|.
\]
The upper inequality is strict if the interior of a connected Seifert surface realizing $\chi_L$ is properly isotopic to a fiber of $M\to S^1$.
\end{theorem}

The lower bound follows by testing the stability inequality on cutoffs tending to one and using the Gauss equation. For the upper bound, we minimize separately in the isotopy class of each component of a surface realizing $\chi_L$. The sum of the resulting integration currents has the prescribed meridional periods, even if their supports intersect. The Gauss--Bonnet formula then gives the upper bound. In terms of the Thurston norm, $|\chi_L|$ is the minimum of the norm over the affine family of relative classes compatible with the meridians (Remark~\ref{rem:LA-norm}).

For a knot $K$ of Seifert genus $g_0$, one has $\chi_K=1-2g_0$. If a global minimizer has genus $g_*$, Proposition~\ref{prop:genus-bound} gives
\begin{equation}\label{eq:genus-intro}
 g_0\le g_*\le 2g_0-1,\qquad
 \pi(2g_*-1)<\cA(Y,K)\le 2\pi(2g_0-1).
\end{equation}
In particular every minimizer for a genus-one knot is a once-punctured torus. For the figure-eight knot every minimizer is isotopic to the fiber. The length of the preferred longitude on the maximal cusp and the strict upper bound for a fiber give
\[
 2\sqrt{3}\le\cA(\Sthree,4_1)<2\pi
\]
(Corollary~\ref{cor:figure-eight}). Thus the global minimum is the least area of a punctured torus in the fiber class considered in \cite[Section~7]{CHMR2017}. For higher-genus knots it remains open whether every global minimizer has minimum genus. Prescribing any genus $g\ge2g_0$ gives the same infimum, approached by adding thin handles to a global minimizer (Proposition~\ref{prop:fixed-genus}).

\subsection*{Exact values}
Adams proved that an embedded incompressible thrice-punctured sphere in a finite-volume hyperbolic $3$-manifold is isotopic to a totally geodesic one \cite{Adams1985}. Collin, Hauswirth, Mazet, and Rosenberg proved that every proper minimal immersion of a thrice-punctured sphere is already totally geodesic \cite[Theorem~D]{CHMR2017}. Its area is therefore $2\pi$. The strict stability estimate of Proposition~\ref{prop:area-euler} excludes all competing topologies below the next threshold for a link with three components.

\begin{theorem}\label{thm:exact-intro}
Let $L=K_1\cup K_2\cup K_3$ be an oriented three-component link as in Theorem~\ref{thm:main}, with $[L]=0$.
\begin{enumerate}
 \item If $L$ bounds a smooth Seifert surface homeomorphic to a pair of pants, then
 \[
  \cA(Y,L)=2\pi .
 \]
 The global minimizers are exactly the totally geodesic thrice-punctured spheres in $Y\setminus L$ that are ideal Seifert surfaces for $(Y,L)$, and every proper isotopy class of pair-of-pants Seifert surfaces contains exactly one of them.
 \item Otherwise $\cA(Y,L)>3\pi$.
\end{enumerate}
In particular $\cA(Y,L)\ge2\pi$ for every such link, with equality if and only if $L$ bounds a pair of pants.
\end{theorem}

Pretzel links with even coefficients provide an infinite family of examples in $\Sthree$.

\begin{corollary}\label{cor:pretzel-intro}
For integers $a,b,c\ge1$, let $L=P(2a,2b,2c)\subset\Sthree$ be the pretzel link, oriented as the boundary of its pretzel surface. Then $\Sthree\setminus L$ is hyperbolic and
\[
 \cA(\Sthree,L)=2\pi .
\]
Every global minimizer is a totally geodesic thrice-punctured sphere, and the pretzel surface is isotopic to one of them. The links in this family are pairwise distinct for distinct unordered triples $\{a,b,c\}$.
\end{corollary}

The minimum distinguishes orientations within this family. Reversing one component of $P(2a,2b,2c)$ raises the minimum above $3\pi$, and the lower bound grows with the sum of the two twist parameters incident to that component (Proposition~\ref{prop:pretzel-orientations}). For the Borromean rings in their closed-braid orientation the same argument gives $3\pi<\cA<6\pi$ (Remark~\ref{rem:orientation-dependence}).

For a six-component link we obtain $\cA(Y,L)\ge4\pi$, with equality precisely when $L$ bounds two disjoint pairs of pants (Theorem~\ref{thm:six-pants}). In the equality case every global minimizer is disconnected. Conversely, if each of two three-component sublinks bounds a pair of pants in the complement of the other, their minimal representatives are disjoint. A chain of six round circles realizes equality (Example~\ref{ex:six-chain}).

For knots of genus one, the extreme value $2\pi$ has a geometric characterization: $\cA(Y,K)=2\pi$ if and only if every genus-one Seifert surface is isotopic to a totally geodesic one (Proposition~\ref{prop:genus-one-criterion}). Totally geodesic Seifert surfaces are rare, but Adams and his collaborators constructed infinite families of them \cite{AdamsSchoenfeld2005,AdamsEtAl2008}. Combined with the classification of Seifert surfaces of certain pretzel knots by Goda and Ishiwata \cite{GodaIshiwata2006}, their construction gives an infinite family of knots for which the criterion applies.

\begin{theorem}\label{thm:pretzel-knot-intro}
For every odd integer $p\ge3$, the pretzel knot $K_p=P(p,p,p)\subset\Sthree$ is hyperbolic, has genus one, and satisfies
\[
 \cA(\Sthree,K_p)=2\pi .
\]
The global minimizer is unique. It is a totally geodesic once-punctured torus, and its compactification is isotopic to the standard genus-one pretzel surface of $K_p$. The knots $K_p$ are pairwise distinct.
\end{theorem}

\subsection*{Methods}

\emph{Boundary conditions as periods.} Since a minimizing sequence may leave every isotopy class and its boundary lies at infinity, neither the topology nor the boundary condition can be imposed directly on a limit. We replace the boundary condition by the requirement that the surface meet each meridian $\mu_i$ of $L$ algebraically once. This intersection number is the period of the surface on a compactly supported Thom form of $\mu_i$, and such periods pass to local weak limits of integral currents. The direct method therefore produces a locally integral cycle of least mass with the prescribed periods, which by codimension-one regularity is a smooth stable minimal surface, possibly with several components and with multiplicities. Stability and finite area give it finite topology, and the end theorem of Collin, Hauswirth, and Rosenberg \cite{CHR2018} describes its intersections with deep horotori.

\emph{Recovering the ends.} The periods prescribe only the algebraic sum of the end degrees in each cusp, and a priori ends of opposite orientations, or ends with multiplicity, might cancel. Here the exponential geometry of the cusps intervenes. Beyond height $t$, an end has area bounded below by a positive multiple of $e^{-t}$, whereas the annulus on the horotorus between two adjacent ends of opposite orientations has area $O(e^{-2t})$. Exchanging the two tails for this annulus preserves all periods and, for large $t$, strictly decreases the mass. Hence a minimizer has exactly one end, of multiplicity one, in each cusp. Related replacements appear in \cite[Section~3]{Ruberman1987} and \cite[Lemma~2.7]{Hass2015}.

\emph{Regularity at the link.} In upper half-space coordinates each end is a periodic minimal graph over a vertical half-plane. Its flux vanishes. A Poincar\'e inequality on the period circle gives exponential decay of the energy in the Euclidean height $y$, and interior elliptic estimates give the same decay for all derivatives of the graph function about its limiting constant. In the filling coordinate $r=1/y$ the difference is flat at $r=0$. This gives the smooth extension across the link (Lemmas~\ref{lem:cusp-decay} and~\ref{lem:graphical-compactification}).

\subsection*{Relation to previous work}
Douglas and Rad\'o solved the classical Plateau problem for disks \cite{Douglas1931,Rado1930}. Seifert's algorithm constructs an oriented spanning surface from any oriented link diagram \cite{Seifert1935}. For a nontrivial knot in $\Sthree$, Thurston's hyperbolization theorem gives a complete finite-volume hyperbolic metric on its complement whenever the knot is neither a torus knot nor a satellite \cite{Thurston1982,ThurstonNotes}.

Minimal surfaces have been a tool in $3$-manifold topology at least since the work of Meeks and Yau and of Schoen and Yau \cite{MeeksYau1980,SchoenYau1979}. Minimization in a fixed isotopy or homotopy class was developed by Freedman, Hass, and Scott \cite{FreedmanHassScott1983} and by Hass and Scott \cite{HassScott1988}. In the finite-volume hyperbolic setting, Ruberman constructed least-area representatives of essential surfaces, with a possible one-sided double cover in the embeddedness conclusion \cite[Corollary~3.12 and Theorem~3.16]{Ruberman1987}; see also \cite[Section~4]{LackenbyTsvietkova2026}. Hass, Rubinstein, and Wang obtained proper least-area immersions in proper homotopy classes, minimizing on compact subsurfaces relative to their boundaries \cite[Theorem~4.4]{HassRubinsteinWang1999}, and Collin, Hauswirth, Mazet, and Rosenberg proved existence in the isotopy class of a proper, incompressible, nonseparating surface of finite topology \cite[Theorem~10]{CHMR2017}, with the correction in \cite{CHMR2019}. We use this fixed-class existence theorem for comparison surfaces. The minimum in \eqref{eq:area-definition-intro} ranges over all isotopy classes, including those of stabilized Seifert surfaces.

In geometric measure theory, free topology is the natural setting: the direct method for integral currents imposes no restriction on the genus \cite{FedererFleming1960,Federer1969,Simon2018}, and for the oriented Plateau problem with compact boundary, Hardt and Simon established boundary regularity and embeddedness \cite{HardtSimon1979,HardtSimon1979Announcement}. Homological minimization likewise leaves the genus free. Hass proved existence in compact manifolds and in regular covers of compact manifolds \cite[Lemma~2.1]{Hass1988}, and Brock and Dunfield used this construction to study the least-area norm on closed hyperbolic $3$-manifolds \cite[Section~3]{BrockDunfield2017}.

Least-area Seifert surfaces have also been studied in compact knot exteriors, where the longitude can be prescribed on the boundary torus. Edmonds used least-area methods to construct invariant minimum-genus Seifert surfaces for periodic knots \cite{Edmonds1984}. Schultens, with an appendix by Kapovich \cite[Definition~3 and Appendix~A]{Schultens2010}, uses a strictly convex boundary and allows the longitude to move in a foliation while minimizing in a proper isotopy class, and Hirasawa, Hiura, and Sakuma give an account of the existence result for fixed longitude and minimum genus in a compact exterior with convex boundary \cite[Section~5, Lemma~5.1 of the arXiv version]{HirasawaHiuraSakuma2023}. For combinatorial area, Dunfield and Hirani formulated a global minimization problem with variable genus and a longitudinal homology condition in a triangulated exterior \cite[Section~5]{DunfieldHirani2011}.

Other variational problems in cusped manifolds use different families of competitors. Huang and Wang study closed least-area surfaces \cite{HuangWang2017}, and Han defines a least-area norm using closed surfaces dual to a specified subspace of cohomology \cite[Definition~3.2.1]{Han2024}. Mazet and Rosenberg ask for the smallest area among minimal hypersurfaces and discuss the once-punctured torus in the figure-eight complement as a possible extremal example \cite[Section~8]{MazetRosenberg2017}, and Collin, Hauswirth, Mazet, and Rosenberg consider the corresponding question for properly embedded noncompact minimal surfaces \cite[Section~7]{CHMR2017}. None of these problems prescribes a Seifert boundary condition.

Finally, for a link in $\Sthree$ all our competitors represent the same class in $H_2(X,\partial X;\Z)$, where $X$ is the compact exterior: the meridians form a basis of $H_1(X;\Z)$, and the Poincar\'e dual of an oriented Seifert surface takes the value one on each of them. For general $Y$ the compatible classes form the affine set of Proposition~\ref{prop:compatible-classes}. In either case homology does not determine the ends of a minimizer, and the analytic issue is to recover them, together with their smooth compactifications, from the homological constraints.

Sections~\ref{sec:background}--\ref{sec:existence} establish the period formulation, the cusp estimates, and Theorem~\ref{thm:main}. Section~\ref{sec:invariants} treats invariance and connectedness. Section~\ref{sec:genus} proves the area comparison for links and the genus estimates for knots. The exact values and examples are in Section~\ref{sec:pants}, followed by open questions in Section~\ref{sec:questions}.

\section{Background and conventions}\label{sec:background}
This section fixes conventions for the cusps and for the smooth filling, and recasts the boundary condition in a form suited to the direct method. The boundary orientation of a Seifert surface is recorded by its intersection number with each filling meridian, and we express these numbers as periods of compactly supported closed forms, which pass to local weak limits of integral currents.

\subsection{The exterior and the smooth filling}
Choose disjoint solid torus neighborhoods $\nu(K_i)$ and put
\[
 X=Y\setminus\operatorname{int}\nu(L),\qquad
 \partial X=T_1\sqcup\cdots\sqcup T_m.
\]
The interior of $X$ is the link complement $M$. Each torus $T_i$ carries the filling meridian $\mu_i$, which is part of the data; we orient it as the boundary of a positive normal disk to the oriented component $K_i$, so that, with our intersection convention, every Seifert surface has algebraic intersection $+1$ with $\mu_i$.

After truncation of the hyperbolic cusps, the complement of a compact core in $M$ is a disjoint union of ends
\begin{equation}\label{eq:cusp-metric}
 C_i=T_i\times[0,\infty),\qquad
 g=dt^2+e^{-2t}h_i,
\end{equation}
where $h_i$ is flat. Write $T_i(t)=T_i\times\{t\}$ and let $a_i=\Area_{h_i}(T_i)$. Then
\begin{equation}\label{eq:cusp-scaling}
 \Area_g(T_i(t))=a_i e^{-2t},\qquad
 \operatorname{Length}_g(\gamma\times\{t\})
 =e^{-t}\operatorname{Length}_{h_i}(\gamma).
\end{equation}

The smooth structure along the link is the one described in the introduction. On each cusp torus we choose affine angular coordinates $\theta,\varphi\in\R/(2\pi\Z)$, with $\varphi$ in the meridional direction and $\theta$ in a complementary longitudinal direction, and we fill in the cusp by the map
\[
 (\theta,\varphi,t)\longmapsto
 \bigl(\theta,e^{-t}e^{\sqrt{-1}\varphi}\bigr)
 \in S^1\times(D^2\setminus\{0\}),
\]
which adds the oriented component $K_i$ as the core. The resulting smooth pair is identified with $(Y,L)$ by a diffeomorphism of pairs, and we use the induced identification of the interiors; in this way the smooth completion and the representative of the hyperbolic metric are fixed together.

In terms of the filling radius $r=e^{-t}$, the metric becomes
\[
 g=\frac{dr^2}{r^2}+r^2h_i.
\]
It degenerates at the core, so boundary regularity theory for a smooth ambient metric does not apply; smoothness of the minimizers along $L$ will instead be derived from the minimal graph equation in the cusp. Remark~\ref{rem:smooth-marking} explains why the filling coordinates have to be fixed.

Recall that $\cF(Y,L)$ consists of the compact oriented smooth embedded surfaces $F\subset Y$ with $\partial F=L$ as oriented manifolds and without closed components. Disconnected surfaces are allowed; for a knot, the requirement that every component have nonempty boundary forces connectedness.

\begin{definition}\label{def:admissible}
An \emph{ideal Seifert surface} for $(Y,L)$ is an oriented smooth properly embedded surface $\Sigma\subset M$, with no boundary in $M$, whose compactification $\overline\Sigma\subset Y$ is a compact embedded oriented surface with
\[
 \partial\overline\Sigma=L,
\]
with matching orientations and no closed components. We require this compactification to be locally flat along $L$; in particular, it has an annular collar at each component of $L$, with oriented longitudinal degree $+1$.
\end{definition}

As in the introduction, $\cS(Y,L)$ denotes this family, and
\[
 \cS_{\mathrm{sm}}(Y,L)=\{F\setminus L:F\in\cF(Y,L)\}
\]
the subfamily of interiors of smooth Seifert surfaces. Each competitor has finite topology, but no uniform bound on the genus is imposed. Theorem~\ref{thm:main} shows that every minimizer in the larger, locally flat family belongs to $\cS_{\mathrm{sm}}(Y,L)$.

Since the hyperbolic metric does not extend over $L$, the hyperbolic area of a compact Seifert surface always means the area of its interior $F\setminus L$. The following computation shows that this area is finite, and records the form of a smooth collar in the filling coordinates.

\begin{lemma}\label{lem:smooth-collar-area}
If $F\in\cF(Y,L)$, then $\Area_M(F\setminus L)<\infty$.
\end{lemma}

\begin{proof}
The part of $F$ outside a collar of $\partial F$ is compact and disjoint from $L$, so only the collars need to be considered. We first show that, after shrinking it, each collar is a graph over the normal radius, that is, it admits a parametrization
\[
 (\theta,r)\longmapsto
 \bigl(\theta,r e^{\sqrt{-1}f(\theta,r)}\bigr),
 \qquad 0\le r<r_0,
\]
where $f$ is a smooth circle-valued function, with a smooth real lift on each of finitely many angular charts. Since $\theta$ restricts to a coordinate along $L=\partial F$, it can be used as one coordinate on a thin surface collar. If $s\ge0$ is the inward parameter and $z$ the normal disk coordinate, smoothness gives
\[
 z(\theta,s)=s\,v(\theta,s),\qquad v(\theta,0)\ne0,
\]
where the condition $v(\theta,0)\ne0$ expresses the fact that the inward tangent vector is independent of the tangent to $L$. Hence
$r=s|v(\theta,s)|$ is a smooth collar coordinate with
$\partial r/\partial s=|v(\theta,0)|>0$ at the boundary, and the inverse function theorem gives the coordinates $(\theta,r)$, in which the phase $f$ is smooth.

Write $h_i=A\,d\theta^2+2B\,d\theta\,d\varphi+C\,d\varphi^2$, where
$A>0$, $C>0$, and $D=AC-B^2>0$. On the surface $\varphi=f(\theta,r)$, put
\[
 P=A+2Bf_\theta+Cf_\theta^2.
\]
The induced metric has entries
\[
 g_{\theta\theta}=r^2P,\qquad
 g_{rr}=r^{-2}+r^2Cf_r^2,\qquad
 g_{\theta r}=r^2(B+Cf_\theta)f_r.
\]
Its determinant is
\[
 \det(g|_F)
 =P+r^4\bigl(CP-(B+Cf_\theta)^2\bigr)f_r^2
 =P+r^4D f_r^2.
\]
Since the derivatives of $f$ are bounded on the closed collar, the area density
$\sqrt{P+r^4D f_r^2}\,d\theta\,dr$ is bounded, and the collar has finite area.
\end{proof}

An arbitrary locally flat competitor need not meet every deep horotorus in a single curve, and it may have infinite area; such competitors do not affect the infimum. A convenient subclass is obtained by extending compact surfaces in $X$ by vertical annuli in the cusps and smoothing the seams (Lemma~\ref{lem:finite-competitor}), and the proof of Theorem~\ref{thm:main} will show that minimizers have graphical annular ends.

\subsection{The homological condition}
We recall the homological obstruction to the existence of Seifert surfaces. Integral coefficients are essential here, since $H_1(Y;\Z)$ may have torsion.

\begin{lemma}\label{lem:seifert-obstruction}
The following conditions are equivalent:
\begin{enumerate}
 \item $[L]=0$ in $H_1(Y;\Z)$;
 \item there is a compact smooth oriented embedded surface in $Y$, without closed components, whose oriented boundary is $L$;
 \item there is $\phi\in H^1(X;\Z)$ such that $\phi(\mu_i)=1$ for every $i$.
\end{enumerate}
\end{lemma}

\begin{proof}
If $F$ is such a surface, its fundamental chain has boundary $L$, so $[L]=0$. Intersecting loops in $X$ with the properly embedded oriented surface $F\cap X$ also gives the class in (3).

For the converse, the exact sequence of the pair, together with the Thom isomorphism for the oriented normal disk bundles of the $K_i$, contains
\begin{equation}\label{eq:meridian-sequence}
 H^1(Y;\Z)\longrightarrow H^1(X;\Z)
 \xrightarrow{\delta}\Z^m
 \xrightarrow{j}H^2(Y;\Z).
\end{equation}
With the above orientations,
\[
 \delta(\phi)=(\phi(\mu_1),\ldots,\phi(\mu_m)),\qquad
 j(1,\ldots,1)=\PD_Y([L]).
\]
If $[L]=0$, exactness produces a class as in (3); since Poincar\'e duality and \eqref{eq:meridian-sequence} are taken over $\Z$, torsion is accounted for.

Represent $\phi$ by a smooth map $f:X\to S^1$. On $T_i$, choose a longitude $\lambda_i$ completing $\mu_i$ to a basis, and write $r_i=\phi(\lambda_i)$. By a homotopy in a collar, we may arrange that
\[
 f|_{T_i}(x,y)=\exp(2\pi\sqrt{-1}(x+r_i y)),
\]
where $x$ is the meridional coordinate and $y$ is the longitudinal coordinate. A fiber of this boundary map is a single simple curve of slope $\lambda_i-r_i\mu_i$.

The inverse image of a regular value of $f$ is a compact properly embedded oriented surface in $X$ with exactly one boundary curve, of longitudinal degree $+1$, on each $T_i$. Each such curve is joined to the oriented core $K_i$ by a smooth embedded annulus in the filling solid torus, and adding these annuli and deleting any closed components gives the surface in (2).
\end{proof}

Lemma~\ref{lem:seifert-obstruction} is the usual existence criterion for Seifert surfaces; see also \cite{Kim2026} for an algorithmic approach via surgery presentations.

\begin{remark}\label{rem:homology-necessary}
Hyperbolicity of the complement does not imply $[L]=0$. For example, let $J\subset\Sthree$ be a hyperbolic knot, let $Y$ be its zero surgery, and let $L$ be the core of the filling solid torus. Then $Y\setminus L$ is homeomorphic to the hyperbolic complement of $J$. However, $H_1(Y;\Z)\cong\Z$ and $[L]$ is a generator. Indeed, the knot exterior has homology generated by its meridian; zero filling kills the preferred longitude, which is already zero in that homology, and the new core represents the original meridian. Thus $L$ has no oriented Seifert surface in $Y$.
\end{remark}

\begin{remark}\label{rem:coexistence}
The two hypotheses of Theorem~\ref{thm:main} are of a different nature: hyperbolicity is a property of $M$ alone, whereas the condition $[L]=0$ concerns the filling meridians. By Lemma~\ref{lem:seifert-obstruction}, $[L]=0$ holds exactly when some $\phi\in H^1(M;\Z)$ takes the value one on every $\mu_i$. If $\phi$ restricts to a primitive class on each cusp torus, the slopes $\mu_i$ with $\phi(\mu_i)=1$ form, on the $i$th cusp torus, an infinite family $\mu_i^0+n\lambda_i$, $n\in\Z$, where $\lambda_i$ is the boundary slope of a surface dual to $\phi$. Thus a single hyperbolic manifold $M$ is the complement of a null-homologous link in infinitely many ways, and in general also the complement of links that are not null-homologous.

(1) Let $J\subset\Sthree$ be a hyperbolic knot and $Y=S^3_{p/q}(J)$. Then $H_1(Y;\Z)\cong\Z/p\Z$, with $\Z/0\Z=\Z$, and the surgery core represents a generator. Hence the core is null-homologous exactly for the slopes $1/n$, which give integral homology spheres; Remark~\ref{rem:homology-necessary} is the case $p=0$.

(2) More generally, let $L\cup J\subset\Sthree$ be a hyperbolic link and $Y=S^3_{p/q}(J)$. By Thurston's hyperbolic Dehn surgery theorem \cite{ThurstonNotes}, $Y\setminus L$ is hyperbolic for all but finitely many slopes $p/q$. The meridian $\mu_J$ generates $H_1(Y;\Z)\cong\Z/p\Z$, and $[K_i]=\lk(K_i,J)[\mu_J]$. Thus $[L]=0$ precisely when $\sum_i\lk(K_i,J)$ belongs to $p\Z$. The following examples illustrate these homological possibilities. The volumes quoted for individual slopes are numerical SnapPy values \cite{SnapPy}.
\begin{enumerate}[label=\textup{(\alph*)}]
 \item If $K\cup J$ is the Whitehead link, then $\lk(K,J)=0$ and $J$ is unknotted, so $K$ is a null-homologous knot in the lens space $S^3_{p/q}(J)$. It bounds a punctured torus already in the solid torus $\Sthree\setminus\nu(J)$. For every slope giving a hyperbolic complement its Seifert genus is therefore one, and Proposition~\ref{prop:genus-bound} shows that every global minimizer is a once-punctured torus. For $p/q=5$ the computed volume is approximately $3.2969$.
 \item Let $K_1\cup K_2\cup K_3$ be the three-chain link $L6a5$, whose complement is the magic manifold, oriented so that $\lk(K_1,K_3)=1$ and $\lk(K_2,K_3)=-1$. In the lens space $Y=S^3_5(K_3)$ the classes $[K_1]=-[K_2]$ generate $H_1(Y;\Z)\cong\Z/5$, so neither component is null-homologous, while $L=K_1\cup K_2$ is. The computed volume of $Y\setminus L$ is approximately $5.0412$. Its sublink classes satisfy the connectedness criterion of Proposition~\ref{prop:homology-connected}.
 \item In the link $L9a43$, two components $K_1$ and $K_2$ each link the third component $J$, a trefoil, once. After $0$-surgery on $J$, and for suitable orientations, the classes $[K_1]=-[K_2]$ generate $H_1(Y;\Z)\cong\Z$. The computed volume of $Y\setminus(K_1\cup K_2)$ is approximately $10.836$.
\end{enumerate}

(3) Such links exist in every closed orientable $3$-manifold, with arbitrary prescribed classes of the components. Myers proved that a compact properly embedded $1$-manifold in a compact $3$-manifold whose boundary contains no $2$-spheres or projective planes is homotopic, relative to its boundary, to an excellent $1$-manifold \cite{Myers1993}, and by Thurston's hyperbolization theorem the exterior of an excellent $1$-manifold has hyperbolic interior. A homotopy does not change the homology classes of the components. Hence, given classes $a_1,\ldots,a_m\in H_1(Y;\Z)$ with $a_1+\cdots+a_m=0$, we may represent them by disjoint embedded loops and apply Myers' theorem, obtaining a link $L=K_1\cup\cdots\cup K_m$ with hyperbolic complement and $[K_i]=a_i$. In particular, every closed orientable $3$-manifold contains null-homotopic knots with hyperbolic complement, to which Theorem~\ref{thm:main} applies.
\end{remark}

When $[L]=0$, the cohomology classes of the exterior that are dual to Seifert surfaces are not unique in general; they form an affine set, which we now describe.

\begin{proposition}\label{prop:compatible-classes}
Let $i:X\hookrightarrow Y$, and identify $H_2(X,\partial X;\Z)$ with $H^1(X;\Z)$ by Poincar\'e--Lefschetz duality. Set
\[
 \mathscr H_L=\{\phi\in H^1(X;\Z):\phi(\mu_i)=1\text{ for }1\le i\le m\}.
\]
If $\mathscr H_L$ is nonempty and $\phi_0\in\mathscr H_L$, then
\begin{equation}\label{eq:affine-classes}
 \mathscr H_L=\phi_0+\operatorname{im}\bigl(i^*:H^1(Y;\Z)\to H^1(X;\Z)\bigr).
\end{equation}
Every compact oriented Seifert surface determines a class in this affine set. If $Y=\Sthree$, the set consists of the single class dual to $(1,\ldots,1)$ in the meridian basis.
\end{proposition}

\begin{proof}
The period condition is exactly $\delta(\phi)=(1,\ldots,1)$ in \eqref{eq:meridian-sequence}. Thus two compatible classes differ by an element of $\ker\delta$, which equals $\operatorname{im}i^*$ by exactness. Intersection with a Seifert surface has the required meridional values. For a link in $\Sthree$, $H_1(X;\Z)$ is freely generated by its oriented meridians, so those values determine the cohomology class uniquely. This also follows from \eqref{eq:affine-classes} because $H^1(\Sthree;\Z)=0$.
\end{proof}

More generally, the compatible integral class is unique whenever $H^1(Y;\Z)=0$ and $[L]=0$. Uniqueness of the class does not, however, make the existence of a smooth multiplicity-one representative with the required ideal ends automatic. One should also keep in mind the distinction between ordinary and locally finite homology: for a knot in $\Sthree$ one has $H_2(M;\Z)=0$, whereas $H_2(X,\partial X;\Z)\cong\Z$. The interior of a Seifert surface carries a locally finite fundamental class, corresponding to the latter group, but no compact fundamental cycle; for this reason the minimization theorems for closed surfaces do not directly supply the required ideal representative.

\begin{remark}\label{rem:sphere-slopes}
For a link in $\Sthree$, the boundary slope of a Seifert surface for the whole link need not be the preferred longitude of the individual component. Let $\lambda_i$ be that individual preferred longitude. With the usual oriented meridians,
\[
 [\lambda_i]=\sum_{j\ne i}\lk(K_i,K_j)[\mu_j]
 \quad\text{in }H_1(X;\Z).
\]
Writing the boundary slope on $T_i$ as $\lambda_i+p_i\mu_i$ and using that the total oriented boundary is zero in $H_1(X;\Z)$ gives
\[
 p_i=-\sum_{j\ne i}\lk(K_i,K_j).
\]
In a general $Y$, preferred longitudes and linking numbers need not be defined; the arguments below use only the meridional degree.
\end{remark}

\begin{lemma}\label{lem:finite-competitor}
If $[L]=0$, there is $\Sigma_0\in\cS(Y,L)$ of finite area.
\end{lemma}

\begin{proof}
Take the compact surface in $X$ supplied by Lemma~\ref{lem:seifert-obstruction}. By an isotopy supported in a compact collar of $\partial X$, its boundary curve on $T_i$ becomes the flat geodesic of the same primitive slope, and we attach to this curve the vertical annulus above the geodesic in $C_i$. If the geodesic has $h_i$-length $\ell_i$, the part of the annulus above height $s$ has area
\begin{equation}\label{eq:vertical-area}
 \int_s^\infty\ell_i e^{-t}\,dt=\ell_i e^{-s}.
\end{equation}
Smoothing the finitely many seams takes place in a compact region and adds finite area. Since the longitudinal degree is one, the annular ends compactify to the components of $L$.
\end{proof}

\subsection{Currents and compactly supported period conditions}
We use locally integral currents with integer coefficients. A locally integral $2$-cycle $T$ in $M$ satisfies $\partial T=0$ against compactly supported test forms; its total mass $\Mass(T)$ may be finite even when its support is noncompact. If $\Sigma$ is an oriented embedded surface of finite area, $\llbr{\Sigma}$ denotes its integration current, and
\[
 \Mass(\llbr{\Sigma})=\Area_M(\Sigma).
\]
We use local weak convergence, lower semicontinuity of mass, and the Federer--Fleming compactness theorem \cite{FedererFleming1960,Federer1969,Simon2018}.

Choose a smooth compact meridian loop $\mu_i$ in each cusp. An oriented tubular neighborhood of $\mu_i$ has a closed Thom $2$-form $\eta_i$ of compact support, normalized to have integral one on each normal disk. For a proper oriented surface transverse to the loop,
\begin{equation}\label{eq:thom-pairing}
 \llbr{\Sigma}(\eta_i)=\mu_i\mathbin{\cdot}\Sigma.
\end{equation}
Consequently, every ideal Seifert surface satisfies
\begin{equation}\label{eq:periods}
 \llbr{\Sigma}(\eta_i)=1\qquad(1\le i\le m).
\end{equation}
The forms need not be linearly independent in compactly supported cohomology.

\begin{lemma}\label{lem:move-meridian}
Let $\eta_i^{\,s}$ be a compactly supported Thom form for the same oriented meridian moved to height $s$. If $T$ is a locally integral cycle, then
\[
 T(\eta_i^{\,s})=T(\eta_i).
\]
\end{lemma}

\begin{proof}
The two meridians are isotopic through a compact annulus. Their compactly supported Poincar\'e dual classes agree. Therefore $\eta_i^{\,s}-\eta_i=d\beta$ for a compactly supported $1$-form $\beta$, and
\[
 T(\eta_i^{\,s})-T(\eta_i)=T(d\beta)=\partial T(\beta)=0.
\]
\end{proof}

We will also use the following standard consequence of codimension-one regularity.

\begin{proposition}\label{prop:regularity}
Let $T$ be a locally integral $2$-cycle in a smooth orientable Riemannian $3$-manifold. Suppose that it minimizes mass locally against compactly supported boundaries: for every relatively compact open set $W$ and every integral $3$-current $Q$ supported in $W$,
\[
 \Mass_W(T)\le\Mass_W(T+\partial Q).
\]
Then its support is a smooth embedded minimal surface, possibly disconnected, with a constant positive integer multiplicity and an orientation on each component. The components are proper, two-sided, and stable, and form a locally finite family.
\end{proposition}

\begin{proof}
In a coordinate ball, the codimension-one decomposition writes an integral cycle as a sum of oriented boundaries of nested sets of locally finite perimeter. The decomposition is additive in mass, so each layer is itself minimizing: a better competitor for one layer, added to the unchanged layers, would improve $T$. Minimizing boundaries in a smooth Riemannian $3$-manifold have no singularities, so each layer is a smooth embedded minimal surface, and by the strong maximum principle two layers that touch coincide. Hence the support is locally a smooth embedded surface with locally constant integer multiplicity, and the condition $\partial T=0$ makes orientation and multiplicity constant on each connected component. For the decomposition see \cite[4.5.17]{Federer1969}; for the regularity of codimension-one minimizing currents, applied here with the smooth ambient metric, see \cite{Federer1970} and \cite{Simon1983}, and also \cite[Chapter~6, Corollary~3.20; Chapter~7, Theorem~5.8 and Remark~5.12]{Simon2018}.

Since the support is closed and the decomposition is locally finite, the connected components are proper and have no boundary in the ambient manifold. Each component is oriented, hence two-sided, and a compactly supported normal variation changes $T$ by the boundary of a compactly supported integral $3$-current, so the second variation is nonnegative. Local finiteness of the family of components also follows directly from monotonicity: distinct components meeting a fixed compact set contribute a uniform positive amount of mass in a slightly larger compact set.
\end{proof}

The direct method applies without change to period constraints given by compactly supported closed forms; compactness of the supports is exactly what prevents the constraints from being lost at infinity.

\begin{proposition}\label{prop:period-direct}
Let $N$ be a smooth Riemannian manifold, let $\eta_1,\ldots,\eta_q$ be smooth compactly supported closed $2$-forms, and let $v\in\R^q$. Suppose that
\[
 \mathscr C_v=\{T:\partial T=0,\ T\text{ locally integral},\ \Mass(T)<\infty,
 \ T(\eta_j)=v_j\ (1\le j\le q)\}
\]
is nonempty. Then its mass infimum is attained. It is positive if $v\ne0$. A minimizing current minimizes locally against compactly supported integral boundaries.
\end{proposition}

\begin{proof}
Let $b_v$ be the infimum and choose $T_k\in\mathscr C_v$ with $\Mass(T_k)\to b_v<\infty$. Local Federer--Fleming compactness, followed by a diagonal extraction on a compact exhaustion, gives a locally integral current $T$ with $T_k\rightharpoonup T$ locally and $\partial T=0$ \cite{FedererFleming1960,Federer1969,Simon2018}. Every prescribed period passes to the limit because its test form has compact support. For relatively compact open sets $U_\ell\nearrow N$,
\[
 \Mass_{U_\ell}(T)\le\liminf_k\Mass_{U_\ell}(T_k)\le b_v.
\]
Taking the supremum over $\ell$ gives $\Mass(T)\le b_v$. Thus $T\in\mathscr C_v$, and the definition of $b_v$ gives the opposite inequality. This is the point at which compactness of the supports prevents the loss of admissibility at infinity.

If $v_j\ne0$, then $c_j=\sup_N\|\eta_j\|_{\mathrm{comass}}>0$ and
\begin{equation}\label{eq:positive-mass}
 \Mass(T')\ge |v_j|/c_j>0\qquad(T'\in\mathscr C_v).
\end{equation}
Finally, if $Q$ is an integral $3$-current with compact support, then
\[
 (T+\partial Q)(\eta_j)=v_j+Q(d\eta_j)=v_j.
\]
Its total mass is finite, so it is an admissible competitor. If $\operatorname{spt}Q\subset W\Subset N$, the two currents agree outside $W$, and subtracting their common mass there proves the local minimizing inequality.
\end{proof}

No hyperbolic geometry has been used so far, and Proposition~\ref{prop:period-direct} says nothing about the topology or the ends of the minimizing current. These are the subject of the next section.

\section{Finite-area minimal surfaces in the cusps}\label{sec:cusp}
We now collect the properties of finite-area minimal surfaces in cusped hyperbolic $3$-manifolds that will be applied to the minimizing current. Stability and finite area control its topology. To recover its boundary in the filling we need, in addition, an area comparison that excludes ends of opposite sign in the same cusp, and a decay estimate showing that an end of degree one extends smoothly across the link.

\subsection{A compact core meets every component}
The cusp height has no interior minimum on a minimal surface. Consequently every proper component meets a fixed compact core, where the monotonicity formula charges each component a uniform amount of area.

\begin{lemma}\label{lem:core}
Let $N$ be a complete hyperbolic $3$-manifold of finite volume, and choose a compact core by removing disjoint standard cusp neighborhoods. Every nonempty properly embedded minimal surface component without boundary meets this core. A smooth properly embedded minimal surface without boundary and of finite total area has only finitely many connected components.
\end{lemma}

\begin{proof}
In the coordinates \eqref{eq:cusp-metric},
\[
 \operatorname{Hess}_N t=-(g-dt\otimes dt).
\]
For a minimal surface $S$, tracing over $TS$ gives
\begin{equation}\label{eq:height-laplacian}
 \Delta_S t=-2+|\nabla_S t|^2\le-1.
\end{equation}
A connected component avoiding the core lies in a single cusp. There $t$ attains its minimum on the component, since bounded-height portions of the closed cusp are compact and properness rules out an unattained finite infimum; but \eqref{eq:height-laplacian} is incompatible with an interior minimum. This proves the first assertion.

For the second, fix a radius small enough that metric balls centered in the core have uniformly controlled geometry. Monotonicity gives a constant $v>0$ such that every component meeting the core has area at least $v$ in a fixed compact enlargement of the core, so infinitely many components would have infinite total area.
\end{proof}

\subsection{Stability and finite topology}
For an oriented two-sided minimal surface $S$ in curvature $-1$, the stability inequality is
\begin{equation}\label{eq:stability}
 \int_S(|B|^2-2)u^2\,dA\le\int_S|\nabla u|^2\,dA,
 \qquad u\in C_c^\infty(S),
\end{equation}
where $B$ is the second fundamental form. The same inequality holds for compactly supported Lipschitz functions by approximation.

\begin{lemma}\label{lem:finite-curvature}
Let $S$ be a complete connected two-sided stable minimal surface of finite area in a hyperbolic $3$-manifold. Then
\begin{equation}\label{eq:curvature-estimate}
 \int_S|B|^2\,dA\le2\Area(S),\qquad
 \int_S|K_S|\,dA\le2\Area(S).
\end{equation}
If $S$ is noncompact, it has finite topology.
\end{lemma}

\begin{proof}
Fix $p\in S$. Completeness supplies intrinsic cutoffs $u_R$ which equal one on $B_R(p)$, vanish outside $B_{2R}(p)$, satisfy $0\le u_R\le1$, and have $|\nabla u_R|\le2/R$ almost everywhere. Writing $A=\Area(S)$, stability gives
\[
 \int_S|B|^2u_R^2\,dA
 \le 2\int_Su_R^2\,dA+\int_S|\nabla u_R|^2\,dA
 \le 2A+\frac{4A}{R^2}.
\]
Fatou's lemma gives the first inequality in \eqref{eq:curvature-estimate}. The Gauss equation is
\begin{equation}\label{eq:gauss}
 K_S=-1-\frac12|B|^2.
\end{equation}
Thus $\int_S|K_S|=A+\frac12\int_S|B|^2\le2A$. Huber's theorem now identifies the complete noncompact surface with a compact surface punctured at finitely many points \cite{Huber1957,Zhou2022}.
\end{proof}

We use the following form of the end theorem of Collin, Hauswirth, and Rosenberg \cite{CHR2018}.

\begin{theorem}\label{thm:ends}
Let $S$ be a properly immersed minimal surface of finite topology in a complete finite-volume hyperbolic $3$-manifold $N$.
\begin{enumerate}
 \item[\textup{(a)}] $S$ has finite total curvature, and
 \begin{equation}\label{eq:total-gauss-bonnet}
  \int_S K_S\,dA=2\pi\chi(S).
 \end{equation}
 \item[\textup{(b)}] After truncation, each end of $S$ is an annulus contained in a cusp of $N$ and asymptotic to a totally geodesic cuspidal annulus, allowing a finite covering of the model for an immersed end. More precisely, place the cusp at $\infty$ in upper-half-space coordinates. Then a connected lift of the end to the horoball lies in a vertical Euclidean slab, and its tangent planes converge, as the Euclidean height tends to infinity, to those of a vertical plane.
\end{enumerate}
\end{theorem}

Part (a) and the asymptotic statement in (b) are \cite[Theorem~1.1]{CHR2018}; the slab and tangent-plane description of a lift is the graphical asymptotics established in the proof of that theorem \cite[Section~9]{CHR2018}. These are the only facts from \cite{CHR2018} used below. Combined with the Gauss equation \eqref{eq:gauss}, part~(a) shows that a properly immersed minimal surface of finite topology has finite area, namely
\[
 \Area(S)=-2\pi\chi(S)-\frac12\int_S|B|^2\,dA .
\]
Finite area, in turn, forces the ends to be peripherally essential.

\begin{lemma}\label{lem:essential-end}
Let $E$ be an embedded minimal annular end of finite area, contained in a rank-two cusp $C$ of a complete hyperbolic $3$-manifold and properly embedded there, with one compact boundary circle. Then its core curve is not null-homotopic in $C$. Equivalently, its image in the cusp lattice $\pi_1(C)\cong\Z^2$ is nonzero.
\end{lemma}

\begin{proof}
Suppose the core is null-homotopic in $C$. The universal cover of $C$ is a closed horoball $H\subset\mathbb H^3$, and $E$ lifts to an embedded copy $\widetilde E\subset H$, isometric to $E$. The preimage of $E$ is the union of the deck translates of $\widetilde E$; it is closed, and the family of translates is locally finite, so $\widetilde E$ is closed in $H$ and hence in $\mathbb H^3$. Its boundary $\partial\widetilde E$ is compact. Since $E$ is noncompact, $\widetilde E$ is noncompact, hence unbounded. For every $R>0$ choose $p\in\widetilde E$ with $\operatorname{dist}(p,\partial\widetilde E)>R$. The monotonicity formula for minimal surfaces in $\mathbb H^3$ \cite{Anderson1982} gives
\[
 \Area(E)=\Area(\widetilde E)\ge\Area\bigl(\widetilde E\cap B_R(p)\bigr)\ge2\pi(\cosh R-1),
\]
the area of a totally geodesic disk of radius $R$. Letting $R\to\infty$ contradicts finite area.
\end{proof}

For embedded surfaces, the end theorem takes the following graphical form.

\begin{lemma}\label{lem:embedded-cusp-graph}
Let $E$ be an annular end of a properly embedded minimal surface of finite topology in a complete finite-volume hyperbolic $3$-manifold. Suppose that $E$ lies in a rank-two cusp. After increasing the truncation height, $E$ meets every horotorus in one simple essential closed curve. This curve represents a primitive element of the cusp lattice.

Choose upper-half-space coordinates $(x,y,z)$ with metric $y^{-2}(dx^2+dy^2+dz^2)$, with $x$ parallel to this primitive lattice vector and $z$ perpendicular to it. A lift of the truncated end is a single graph
\[
 \widetilde E=\{(x,y,u(x,y)):x\in\R,\ y\ge y_1\},
 \qquad u(x+\ell,y)=u(x,y),
\]
where $\ell>0$ is the Euclidean length of the primitive vector. The function $u$ is bounded, and the Euclidean gradient $Du$ is bounded and tends to zero as $y\to\infty$.
\end{lemma}

\begin{proof}
By Theorem~\ref{thm:ends}(b), the tangent planes of a lift converge to those of a vertical model plane, so sufficiently far out both the height function $y|_E$ and the projection onto the model plane are submersions. The height function is also proper, since horotorus slabs in the rank-two cusp are compact and $E$ is properly embedded. Above a sufficiently large height it is therefore a locally trivial bundle with compact one-dimensional fibers. Each fiber is a single circle, since two or more circles would give distinct ends of the annular end $E$, and this circle is simple because $E$ is embedded.

These circles are essential in the horotorus. Indeed, each of them is freely homotopic in $C$ to the core of $E$; since $E$ has finite area by the remark following Theorem~\ref{thm:ends}, this core is not null-homotopic by Lemma~\ref{lem:essential-end}. A simple essential curve on a torus represents a primitive lattice element, which we denote by $v$.

Choose $x$ in the direction of $v$, so that $v=(\ell,0,0)$. A connected lift is invariant under this translation and, by Theorem~\ref{thm:ends}(b), is contained in a slab $|z|\le c$. After truncation, its projection modulo $v$ onto
$\bigl(\R/\ell\Z\bigr)\times[y_1,\infty)$ is a proper local diffeomorphism, hence a covering map. This covering has a single sheet, because one circuit of the simple horotorus curve has lattice displacement $v$ itself rather than a proper multiple of it. This proves the graph representation with primitive period, and the slab bound gives $|u|\le c$.

Since the metric is conformally Euclidean, Euclidean and hyperbolic angles agree, and the convergence of the tangent planes gives $Du\to0$, in particular a uniform gradient bound. The convergence of $u$ itself is proved in Lemma~\ref{lem:cusp-decay}.
\end{proof}

The radial coordinate of the filling is the reciprocal of the Euclidean height. The following decay estimate therefore controls the graph to all orders at the core of the filling; it is the analytic heart of the boundary regularity.

\begin{lemma}\label{lem:cusp-decay}
Let $\ell>0$, $y_0>0$, and let $u$ be a smooth $\ell$-periodic function on
$\R\times[y_0,\infty)$ whose graph
\[
 (x,y)\longmapsto (x,y,u(x,y))
\]
is minimal for the metric $y^{-2}(dx^2+dy^2+dz^2)$. Suppose that the Euclidean gradient $Du$ is bounded. Then there exist $c\in\R$ and $\sigma>0$ such that, for every pair of nonnegative integers $a,b$, there is $C_{a,b}<\infty$ with
\begin{equation}\label{eq:cusp-all-decay}
 \bigl|\partial_x^a\partial_y^b(u-c)(x,y)\bigr|
 \le C_{a,b}e^{-\sigma y}
\end{equation}
for all sufficiently large $y$. Consequently $u(x,1/r)-c$ extends by zero at $r=0$ to a smooth function, flat there to every order.
\end{lemma}

\begin{proof}
Write $W=(1+|Du|^2)^{1/2}$ and choose $W_0<\infty$ with $1\le W\le W_0$. The area density is $y^{-2}W$, so its Euler--Lagrange equation is
\begin{equation}\label{eq:cusp-graph-pde}
 \partial_x\left(\frac{u_x}{y^2W}\right)
 +\partial_y\left(\frac{u_y}{y^2W}\right)=0.
\end{equation}
Integrating in the periodic variable shows that
\[
 J(y)=y^{-2}\int_0^\ell\frac{u_y(x,y)}{W(x,y)}\,dx
\]
is constant. Since $|u_y|/W\le1$, we have $|J(y)|\le\ell y^{-2}$. Hence
\begin{equation}\label{eq:cusp-zero-flux}
 J(y)=0\qquad(y\ge y_0).
\end{equation}

Define the weighted tail energy
\[
 H(s)=\int_s^\infty\int_0^\ell
       \frac{|Du|^2}{y^2W}\,dx\,dy.
\]
It is finite, since $|Du|^2/W\le W\le W_0$. It satisfies
\begin{equation}\label{eq:cusp-energy-derivative}
 -H'(s)=s^{-2}\int_0^\ell\frac{|Du(x,s)|^2}{W(x,s)}\,dx.
\end{equation}
Multiply \eqref{eq:cusp-graph-pde} by $u$ and integrate on
$[0,\ell]\times[s,R]$. The side terms cancel by periodicity. On either horizontal boundary we may subtract the slice average
\[
 \bar u(y)=\ell^{-1}\int_0^\ell u(x,y)\,dx
\]
because of \eqref{eq:cusp-zero-flux}. The top boundary term tends to zero as $R\to\infty$: bounded $u_x$ gives a uniform bound on
$|u(x,R)-\bar u(R)|$, while $|u_y|/W\le1$ and the prefactor is $R^{-2}$. We obtain
\begin{equation}\label{eq:cusp-energy-boundary}
 H(s)=-s^{-2}\int_0^\ell
       (u(x,s)-\bar u(s))\frac{u_y(x,s)}{W(x,s)}\,dx.
\end{equation}
Let $C_P=\ell/(2\pi)$ be the circle Poincar\'e constant. By Cauchy--Schwarz and the Poincar\'e inequality,
\begin{align*}
 H(s)
 &\le C_Ps^{-2}\|u_x(\cdot,s)\|_{L^2}
                       \|u_y(\cdot,s)\|_{L^2}\\
 &\le \frac{C_PW_0}{2}s^{-2}
                  \int_0^\ell\frac{|Du(x,s)|^2}{W(x,s)}\,dx
 =-\frac{C_PW_0}{2}H'(s).
\end{align*}
Thus, with $\kappa=2/(C_PW_0)>0$,
\begin{equation}\label{eq:cusp-energy-decay}
 H(s)\le H(s_0)e^{-\kappa(s-s_0)}\qquad(s\ge s_0>y_0).
\end{equation}
This step also covers $H(s_0)=0$, when the graph is constant on that tail.

We next control all derivatives. Put
\[
 A(p)=\frac{p}{\sqrt{1+|p|^2}},\qquad
 a^{ij}(x,y)=\frac{\partial A_i}{\partial p_j}(Du(x,y)).
\]
The eigenvalues of $a^{ij}$ lie between $W_0^{-3}$ and $1$. Equation \eqref{eq:cusp-graph-pde} is equivalently
$\operatorname{div}A(Du)-2A_2(Du)/y=0$.
The functions $v_1=u_x$ and $v_2=u_y$ therefore satisfy
\begin{align}
 \partial_i(a^{ij}\partial_jv_1)
       -\frac2y a^{2j}\partial_jv_1&=0,\label{eq:cusp-linear-x}\\
 \partial_i(a^{ij}\partial_jv_2)
       -\frac2y a^{2j}\partial_jv_2
       +\frac{2}{y^2W}v_2&=0.\label{eq:cusp-linear-y}
\end{align}
Indices are summed over $x,y$. We work on Euclidean disks of fixed radius in the periodic lift, above height $y_0+1$, so the shrinking hyperbolic injectivity radius plays no role, and the ellipticity constants and all lower-order coefficient bounds are uniform. The interior local boundedness and H\"older estimates for divergence-form equations, which allow the bounded zeroth-order term, give uniform H\"older bounds for $Du$ by \eqref{eq:cusp-linear-x}--\eqref{eq:cusp-linear-y}.

The original equation can also be written as
\begin{equation}\label{eq:cusp-nondivergence}
 \left(\delta^{ij}-\frac{u_i u_j}{1+|Du|^2}\right)u_{ij}
 -\frac{2}{y}u_y=0.
\end{equation}
Its coefficients now have uniform H\"older bounds, and the interior Schauder estimates give uniform bounds for $D^2u$ on smaller disks; for this purpose we subtract from $u$ its value at the center of the disk, which leaves the equation unchanged and makes $u$ bounded by the gradient bound. Differentiating repeatedly and applying interior estimates, we obtain uniform bounds for $D^m u$ for every $m\ge1$, and hence for all derivatives of the coefficients in the equations for $v_i$. We use the standard interior estimates of \cite[Chapters~6, 8, and 13]{GilbargTrudinger2001}.

Now take disks of fixed radius smaller than
$\min\{1/8,\ell/8\}$, using the periodic lift near the seam of the cylinder. The local $L^2$-to-$L^\infty$ estimate for $v_i$, followed by the interior derivative estimates just described, yields, for every multi-index $\alpha$,
\[
 |D^\alpha Du(x,s)|
 \le C_\alpha
 \left(\int_{s-1}^{s+1}\int_0^\ell |Du|^2\,dx\,dy\right)^{1/2}.
\]
Here, for each derivative order, the nested disks can be chosen inside the strip $s-1\le y\le s+1$, so the constants depend on $\alpha$ and on the gradient bound, but not on $s$. Since
\[
 \int_{s-1}^{s+1}\int_0^\ell |Du|^2\,dx\,dy
 \le W_0(s+1)^2H(s-1),
\]
equation \eqref{eq:cusp-energy-decay} implies
\[
 |D^\alpha Du(x,s)|\le C_\alpha(s+1)e^{-\kappa s/2}
 \le C'_\alpha e^{-\sigma s}
\]
with, for example, $\sigma=\kappa/4$ after increasing the constants.

In particular $u_y$ is integrable along vertical rays, uniformly in $x$, so $u(x,y)$ converges uniformly to a limit $c(x)$ as $y\to\infty$. The decay of $u_x$ shows that $c(x)$ is a constant $c$, and integrating the bound for $u_y$ from $y$ to infinity proves \eqref{eq:cusp-all-decay} also when $a=b=0$.

Finally, $\partial_r=-y^2\partial_y$ when $y=1/r$, and repeated differentiation expresses $\partial_r^b$ as a finite sum of polynomial multiples of $\partial_y^j$, $j\le b$. Every mixed derivative of $u(x,1/r)-c$ is therefore bounded by
$C r^{-N}e^{-\sigma/r}$ for some $N$, which tends to zero faster than every power of $r$. Hence the extension by zero, including to negative $r$, is smooth and flat at $r=0$.
\end{proof}

\begin{remark}\label{rem:decay-rate}
The decay in Lemma~\ref{lem:cusp-decay} is exponential in the Euclidean height $y=e^t$, hence doubly exponential in hyperbolic height $t$. The corresponding linearized equation is $v_{xx}+v_{yy}-2v_y/y=0$. Its bounded periodic solutions have a constant mode and nonzero Fourier modes of the form $(1+|\lambda|y)e^{-|\lambda|y}e^{\sqrt{-1}\lambda x}$, where $\lambda\in(2\pi/\ell)(\Z\setminus\{0\})$. The lowest frequency therefore gives exponential scale $2\pi/\ell$ for the linearized problem.
\end{remark}

We can now show that an end of longitudinal degree one compactifies smoothly at the added link component.

\begin{lemma}\label{lem:graphical-compactification}
Let $E$ be a properly embedded minimal annular end in $C_i$ whose primitive oriented slope has longitudinal degree $+1$ for the filling meridian. In the marked cusp-compatible filling, $E$ compactifies smoothly to an embedded annulus with oriented boundary $K_i$. In affine filling coordinates its parametrization has the form
\begin{equation}\label{eq:smooth-filling-parametrization}
 F(\theta,r)=
 \bigl(\theta,r\exp(\sqrt{-1}(p\theta+\alpha+q(\theta,r)))\bigr),
 \qquad 0\le r<r_0,
\end{equation}
where $p\in\Z$, $\alpha$ is constant, and $q$ is smooth and flat at $r=0$. In particular, all boundary jets agree with those of a smooth radial annulus.
\end{lemma}

\begin{proof}
We use the upper half-space height $y=e^t$, so that the filling radius is $r=1/y$. By Lemma~\ref{lem:embedded-cusp-graph}, a lift of the end is a single periodic graph over its vertical model plane, with bounded Euclidean gradient and with one primitive period per circuit of the end. Lemma~\ref{lem:cusp-decay} therefore applies, and gives a constant limiting Euclidean height together with decay of the graph correction and all its derivatives.

Since the longitude and the meridian need not be orthogonal, we make the change back to the filling coordinates explicit. Take angular coordinates $\theta,\varphi\in\R/(2\pi\Z)$ as in Section~\ref{sec:background}. Degree one means that the oriented slope is $(1,p)$ for an integer $p$. Set $\psi=\varphi-p\theta$ on a lift. Write the flat metric as
\[
 h_i=A\,d\theta^2+2B\,d\theta\,d\psi+C\,d\psi^2,
 \qquad A>0,\quad AC-B^2>0.
\]
With
\[
 a=\sqrt A,\qquad b=B/\sqrt A,\qquad
 \delta=\sqrt{C-B^2/A}>0,\qquad
 x=a\theta+b\psi,\quad z=\delta\psi,
\]
we have $h_i=dx^2+dz^2$. The end is $z=u(x,y)$, with $u$ periodic of period $\ell=2\pi a$ and with bounded gradient. Lemma~\ref{lem:cusp-decay} gives
$u=c+O(e^{-\sigma y})$ with the same kind of estimate for every derivative.

The relation between the graph and the angular variable is
\begin{equation}\label{eq:cusp-angular-implicit}
 \delta\,\psi=u(a\theta+b\psi,y).
\end{equation}
For large $y$ we have $|b u_x|\le \delta/2$, so the map
$x\mapsto x-(b/\delta)u(x,y)$ is strictly increasing and changes by $\ell$ when $x$ does. It is therefore a diffeomorphism of $\R$ compatible with the periodic quotient, and \eqref{eq:cusp-angular-implicit} determines a single smooth angular graph $\psi=\psi(\theta,y)$.

Set $\alpha=c/\delta$. The implicit equation gives
$\psi-\alpha=(u(a\theta+b\psi,y)-c)/\delta$. When this identity is differentiated, the highest derivative of $\psi$ appears with the coefficient $\delta-bu_x$, which is bounded away from zero, so induction gives exponential decay of $\psi-\alpha$ and of all its mixed derivatives in $\theta$ and $y$. Setting $r=1/y$, the last part of the proof of Lemma~\ref{lem:cusp-decay} shows that
$q(\theta,r)=\psi(\theta,1/r)-\alpha$ is smooth and flat at $r=0$; explicitly, for all nonnegative integers $j,k,N$,
\begin{equation}\label{eq:angular-flatness}
 \lim_{r\downarrow0}r^{-N}\partial_\theta^j\partial_r^k q(\theta,r)=0
\end{equation}
uniformly in $\theta$.

In the filling coordinates the end is therefore parametrized by \eqref{eq:smooth-filling-parametrization}, which is smooth up to $r=0$. At the boundary,
\[
 F_\theta(\theta,0)=(1,0),\qquad
 F_r(\theta,0)=\bigl(0,e^{\sqrt{-1}(p\theta+\alpha)}\bigr),
\]
which are linearly independent, and the parametrization is injective because $\theta$ and $r$ can be read off from the image point. Thus the extension is a smooth embedded annulus with boundary $K_i$ and the prescribed orientation. For $r>0$ the parametrization describes the original end, so adding the circle $r=0$ introduces no seam and changes neither the surface nor its area in $M$.
\end{proof}

\begin{proposition}\label{prop:area-euler}
If $S$ is a connected complete properly embedded two-sided stable minimal surface of finite area in a complete finite-volume hyperbolic $3$-manifold, then $\chi(S)<0$ and
\begin{equation}\label{eq:area-euler}
 -\pi\chi(S)<\Area(S)\le-2\pi\chi(S).
\end{equation}
Equality in the upper bound holds exactly when $S$ is totally geodesic.
\end{proposition}

\begin{proof}
For noncompact $S$, apply Lemma~\ref{lem:finite-curvature} and Theorem~\ref{thm:ends}; for compact $S$, use the ordinary Gauss--Bonnet theorem. In both cases, putting $I=\int_S|B|^2\,dA$, we obtain
\begin{equation}\label{eq:area-identity}
 A+\frac12 I=-2\pi\chi(S).
\end{equation}
Since $A>0$, this proves $\chi(S)<0$, and the inequalities $0\le I\le2A$, the second of which is \eqref{eq:curvature-estimate}, give the non-strict versions of \eqref{eq:area-euler}; equality in the upper bound is equivalent to $I=0$.

It remains to exclude equality in the lower bound, that is, $I=2A$. Consider the quadratic form
\[
 Q(u,v)=\int_S\bigl(\langle\nabla u,\nabla v\rangle+(2-|B|^2)uv\bigr)\,dA.
\]
For the cutoffs in Lemma~\ref{lem:finite-curvature}, dominated convergence and the gradient estimate give $Q(u_R,u_R)\to2A-I=0$. Given $v\in C_c^\infty(S)$, choose $R$ so large that $u_R=1$ near its support. Then
\[
 Q(u_R,v)=\int_S(2-|B|^2)v\,dA.
\]
Stability applied to $u_R+sv$, followed by $R\to\infty$, gives
\[
 0\le 2s\int_S(2-|B|^2)v\,dA+s^2Q(v,v)
 \qquad\text{for every }s\in\R.
\]
Hence the linear coefficient vanishes for every $v$, and $|B|^2=2$ everywhere. Since $S$ is minimal, its principal curvatures are then the constants $1$ and $-1$, and this is incompatible with the Codazzi equation. Indeed, let $\mathcal B$ be the shape operator, choose a local orthonormal principal frame with $\mathcal B e_1=e_1$ and $\mathcal B e_2=-e_2$, and write $\omega(X)=\langle\nabla_Xe_1,e_2\rangle$. The Codazzi equation gives
\[
 2\omega(e_1)e_1=(\nabla_{e_1}\mathcal B)e_2
 =(\nabla_{e_2}\mathcal B)e_1=2\omega(e_2)e_2.
\]
Both coefficients vanish, so the frame is parallel and $S$ is flat, whereas \eqref{eq:gauss} gives $K_S=-2$.
\end{proof}

\begin{remark}\label{rem:area-euler-known}
The area bounds for closed stable minimal surfaces in hyperbolic $3$-manifolds go back to Uhlenbeck and Hass \cite{Uhlenbeck1983,Hass1995}. See also \cite[Section~3]{BrockDunfield2017} and \cite[Remark~3]{CHMR2017}. Mazet and Rosenberg explicitly exclude equality in the lower bound for closed stable surfaces \cite[p.~309]{MazetRosenberg2017} and record the non-strict estimates in the properly embedded noncompact case \cite[p.~313]{MazetRosenberg2017}. The cutoff argument above gives strictness for complete finite-area ends and uses only the local Codazzi equation to rule out equality.
\end{remark}

\subsection{Peripheral degree and tail area}
Consider a smooth finite-area minimal cycle whose components are proper, stable, and oriented, with positive integer weights. By the preceding results it has finitely many components and finitely many standard annular ends, and by Lemma~\ref{lem:embedded-cusp-graph} its sufficiently deep intersection curves with the horotori of a given cusp are disjoint simple essential curves on the same torus, each of primitive slope. They are therefore parallel as unoriented curves. The next two lemmas compare their orientations and the areas of their tails.

\begin{lemma}\label{lem:degree}
Suppose this cycle $T$ satisfies $T(\eta_i)=1$. At the $i$th cusp, let $\sigma_i$ be the common primitive slope of its end curves. Its longitudinal degree has absolute value one. Orienting $\sigma_i$ to have degree $+1$, the end orientations and weights satisfy
\begin{equation}\label{eq:signed-degree}
 \sum_{a=1}^{r_i}\eps_a n_a=1,
 \qquad \eps_a\in\{1,-1\},\quad n_a\in\Z_{>0}.
\end{equation}
In particular, this cusp contains at least one end.
\end{lemma}

\begin{proof}
By Lemma~\ref{lem:move-meridian} we may move the meridian beyond all compact pieces. At a regular height, the evaluation of $T$ on its Thom form is the algebraic intersection number of the meridian with the weighted end curves, so with $q_i=\mu_i\mathbin{\cdot}\sigma_i$ we obtain
\[
 1=q_i\sum_{a=1}^{r_i}\eps_a n_a.
\]
In particular there is at least one end, and since both factors are integers, $q_i=\pm1$. Reversing the orientation of $\sigma_i$ if necessary gives \eqref{eq:signed-degree}.
\end{proof}

\begin{lemma}\label{lem:tail-area}
Let $C=T\times[0,\infty)$ be an embedded horocusp with metric
$dt^2+e^{-2t}h$, and set $T(t)=T\times\{t\}$. Let $S$ be a smooth
properly embedded oriented surface in $C$, with no boundary above height
$s\ge0$. Identify the horotori by vertical projection. If the oriented
slice $S\cap T(t_0)$ at some regular height $t_0>s$ represents
$\sigma\in H_1(T;\Z)$, then
\begin{equation}\label{eq:tail-lower}
 \Area(S\cap\{t\ge s\})\ge e^{-s}\ell_h(\sigma),
\end{equation}
where $\ell_h(\sigma)$ is the Euclidean norm of the corresponding lattice
vector. In particular, this estimate applies to any annular end of slope
$\sigma$ at all sufficiently large $s$.
\end{lemma}

\begin{proof}
At any two regular heights above $s$, the slices are homologous in $T$.
Indeed, the part of $S$ between them is a compact oriented cobordism, and
its projection to $T$ has boundary the difference of the two projected
slices. For a union of oriented curves in the class $\sigma$, the sum of
their lengths in $h$ is at least $\ell_h(\sigma)$, by the triangle inequality
for the lattice displacements of the lifted curves. Thus at almost every
height $t>s$ the total slice length is at least $e^{-t}\ell_h(\sigma)$.
Coarea and $|\nabla_S t|\le1$ give
\[
 \Area(S\cap\{t\ge s\})\ \ge\
 \int_s^\infty \operatorname{Length}(S\cap T(t))\,dt
 \ \ge\ \ell_h(\sigma)\int_s^\infty e^{-t}\,dt .
\]
\end{proof}

\begin{lemma}\label{lem:cancellation}
Let $T$ minimize total mass among finite-mass locally integral cycles satisfying \eqref{eq:periods}. Suppose its support has the regularity and end description above. No cusp contains two ends with opposite orientations relative to their common primitive slope.
\end{lemma}

\begin{proof}
If both signs occur, choose two adjacent curves with opposite signs in the cyclic ordering of the parallel curves on a deep horotorus $T_i(s)$. They cobound an annulus $A_s$ whose interior misses the remaining intersection curves. Its area satisfies
\[
 \Area(A_s)\le a_i e^{-2s}.
\]
Let $E_1(s)$ and $E_2(s)$ be the corresponding tails above height $s$, each taken once and with its orientation in $T$. Their boundary orientations are opposite in homology. Orient $A_s$ so that
\[
 \partial\llbr{A_s}=\partial\llbr{E_1(s)}+\partial\llbr{E_2(s)}.
\]
The current
\[
 T'=T-\llbr{E_1(s)}-\llbr{E_2(s)}+\llbr{A_s}
\]
is a locally integral cycle of finite total mass. This construction remains valid when one of the original weights exceeds one: we remove a single copy of that tail.

Choose $s$ above the supports of all the $\eta_j$. Then $T'(\eta_j)=T(\eta_j)=1$ for every $j$. Since we subtract copies already present with positive weight, Lemma~\ref{lem:tail-area} gives
\[
 \Mass(T')\le\Mass(T)-2\ell(\sigma_i)e^{-s}+a_i e^{-2s}.
\]
Choose $s$ still larger if necessary so that $e^{-s}<2\ell(\sigma_i)/a_i$. The right-hand side is then strictly smaller than $\Mass(T)$, contradicting minimality. Corners on the horotorus cause no problem: $T'$ is an admissible integral current, and smoothing is unnecessary for this comparison.
\end{proof}

\section{Existence of a global minimizer}\label{sec:existence}
We minimize mass over locally integral cycles with the prescribed meridional periods. Compactness gives a minimizing cycle. The cusp estimates determine the number, orientation, and multiplicity of its ends.

\begin{proof}[Proof of Theorem~\ref{thm:main}]
The equivalence of (1) and (2) is Lemma~\ref{lem:seifert-obstruction}, and an ideal Seifert surface as in (3) gives $[L]=0$ through its compactification. We therefore assume $[L]=0$ and prove (3), together with the description of every minimizer.

Fix the meridional Thom forms from Section~\ref{sec:background} and define
\[
 \cC=\{T:\ T\text{ is a locally integral }2\text{-cycle in }M,
 \ \Mass(T)<\infty,\ T(\eta_i)=1\text{ for all }i\}.
\]
By Lemma~\ref{lem:finite-competitor}, $\cC$ is nonempty; put
\[
 b=\inf_{T\in\cC}\Mass(T).
\]
Proposition~\ref{prop:period-direct} applies with $v=(1,\ldots,1)$. It gives a minimizing locally integral cycle $T_*$ with
\begin{equation}\label{eq:limit-periods}
 T_*(\eta_i)=1\qquad(1\le i\le m),
\end{equation}
and
\begin{equation}\label{eq:current-minimum}
 0<\Mass(T_*)=b<\infty.
\end{equation}
Since $T_*$ also minimizes locally against compactly supported boundaries, Proposition~\ref{prop:regularity} applies, and we may write
\begin{equation}\label{eq:component-decomposition}
 T_*=\sum_{\alpha}n_\alpha\llbr{S_\alpha},
\end{equation}
where the $S_\alpha$ are disjoint, proper, smooth, oriented, stable minimal surfaces and the $n_\alpha$ are positive integers. The $S_\alpha$ are complete, being properly embedded in a complete manifold, and they have finite area. By Lemma~\ref{lem:core} the sum is finite, and by Lemma~\ref{lem:finite-curvature} its noncompact components have finite topology; their ends are described by Theorem~\ref{thm:ends} and Lemma~\ref{lem:embedded-cusp-graph}.

We now apply Lemmas~\ref{lem:degree} and~\ref{lem:cancellation} in each cusp: the ends there have the same sign, and the sum of their positive integer weights is one, so each cusp contains exactly one end, of weight one. Since every noncompact component in \eqref{eq:component-decomposition} has an end, it occurs with multiplicity one.

There are no compact components. Indeed, if $S_\alpha$ is compact, we may move each meridian deep enough into its cusp to avoid $S_\alpha$, and Lemma~\ref{lem:move-meridian} gives
\[
 \llbr{S_\alpha}(\eta_i)=0\qquad(1\le i\le m).
\]
Since only the meridional periods are prescribed, deleting $n_\alpha\llbr{S_\alpha}$ would preserve \eqref{eq:limit-periods} and decrease mass.

Thus $T_*=\llbr{\Sigma_*}$ for a surface $\Sigma_*$ with exactly $m$ ends, one in each cusp, of longitudinal degree $+1$. By Lemma~\ref{lem:graphical-compactification}, each end compactifies to a smooth annulus with oriented boundary $K_i$. The cusp neighborhoods are disjoint, so these annuli, together with the compact part of $\Sigma_*$, form a smooth compact embedded oriented surface with boundary $L$. Hence $\Sigma_*\in\cS(Y,L)$.

Every finite-area member of $\cS(Y,L)$ defines a current in $\cC$, so
\[
 b\le\cA(Y,L)\le\Area(\Sigma_*)=b,
\]
which proves (3) and \eqref{eq:main-minimum}. Since there are no closed components, every connected component carries at least one of the $m$ ends, and the number $c$ of components satisfies $1\le c\le m$.

Finally, if $\Sigma\in\cS(Y,L)$ is any surface attaining $\cA(Y,L)$, its integration current belongs to $\cC$ and has mass $b$. The argument above applies to it verbatim, so the stated conclusions hold for every global minimizer.
\end{proof}

\begin{proof}[Proof of Corollary~\ref{cor:homology-sphere}]
The homological condition is automatic when $H_1(Y;\Z)=0$. For a knot there is only one end, and no closed components are allowed. Hence the minimizer is connected.
\end{proof}

\begin{remark}\label{rem:fixed-class}
Theorem~\ref{thm:main} minimizes over all Seifert surfaces with the prescribed oriented boundary. The problem with an additional fixed relative homology class is different: a mass-minimizing representative of that class may contain closed components whose removal changes the class, and our deletion argument says nothing about their absence in that more constrained problem.
\end{remark}

\subsection{Attainment among smooth Seifert surfaces}
Smooth extension identifies the minimum over ideal Seifert surfaces with the minimum over compact smooth spanning surfaces.

\begin{proposition}\label{prop:smooth-infimum}
Suppose $[L]=0$. Then
\begin{equation}\label{eq:smooth-infimum}
 \begin{aligned}
 \cA(Y,L)&=\min_{\Sigma\in\cS(Y,L)}\Area_M(\Sigma)\\
 &=\min_{\Sigma\in\cS_{\mathrm{sm}}(Y,L)}\Area_M(\Sigma)
 =\min_{F\in\cF(Y,L)}\Area_M(F\setminus L).
 \end{aligned}
\end{equation}
Every global minimizer in the larger family has a smooth compactification.
\end{proposition}

\begin{proof}
Theorem~\ref{thm:main} gives the minimum in the larger family, and by Lemma~\ref{lem:graphical-compactification} every minimizer belongs to $\cS_{\mathrm{sm}}(Y,L)$. Since $\cS_{\mathrm{sm}}(Y,L)\subset\cS(Y,L)$, the first two minima agree, and the third equality is the definition of $\cS_{\mathrm{sm}}(Y,L)$. For a knot, the compactification is connected because there is one end and no closed components.
\end{proof}

We conclude this section by explaining why the smooth filling has to be fixed as part of the data.

\begin{remark}\label{rem:smooth-marking}
The radius $r=e^{-t}$ and the affine angular coordinates specify the cusp-compatible filling used throughout. A peripheral homology marking alone does not determine a smooth structure at the added core. For example, the twist
\[
 (\theta,r e^{\sqrt{-1}\varphi})
 \longmapsto
 (\theta,r e^{\sqrt{-1}(\varphi+\log r)})
\]
near $r=0$ is a diffeomorphism away from the core and extends as a homeomorphism across it, but it takes a radial annulus to an annulus spiralling into the core, without a limiting normal ray; with a cutoff, it can be made the identity near the outer boundary of the solid torus. Pulling back the hyperbolic metric by such a map does not change its intrinsic geometry, but it changes which surfaces are smooth at $L$. Our smooth-extension statement therefore refers to the specified filling. The isometries used for invariance in Section~\ref{sec:invariants} are affine on cusp tori and shift the height by a constant, and they do extend smoothly across these fillings.
\end{remark}

\section{The area invariant and the topology of minimizers}\label{sec:invariants}
We now return to topology. By rigidity, the marked hyperbolic complement determines both the minimal area and the set of topological types that realize it, and the area estimate of Proposition~\ref{prop:area-euler} shows that this set is finite.

\subsection{Rigidity and invariance}
The isometry supplied by Mostow--Prasad rigidity extends smoothly across the meridional fillings, and therefore identifies the minimizing families of homeomorphic oriented pairs.

\begin{proposition}\label{prop:invariance}
If $f:(Y,L)\to(Y',L')$ is an orientation-preserving homeomorphism of pairs preserving the link orientations, and both pairs satisfy the hypotheses of Theorem~\ref{thm:main}, then
\[
 \cA(Y,L)=\cA(Y',L').
\]
The homeomorphism induces a correspondence between the abstract topological types of global minimizers.
\end{proposition}

\begin{proof}
The restriction of $f$ to the complements is homotopic to an isometry $h:M\to M'$ by Mostow--Prasad rigidity \cite{Mostow1973,Prasad1973}. It has the same peripheral action as $f$, up to the usual choice of base paths; in particular, it carries the oriented meridian classes of $L$ to those of $L'$, up to the permutation of components induced by $f$.

After a choice of cusp coordinates, an isometry between standard cusps is affine on horotori and shifts the height by a constant. Since it preserves the filling meridians, it extends smoothly across the solid torus fillings: the new longitudinal angle is independent of the old meridional angle, the normal radius is multiplied by a positive constant, and the map on normal disks is a rotation depending smoothly on the longitude, possibly followed by complex conjugation. Hence $h$ carries ideal Seifert surfaces for $(Y,L)$ to ideal Seifert surfaces for $(Y',L')$, preserving area, genus, and the number of ends, and applying $h$ and $h^{-1}$ to the two minimizing families proves the assertions.
\end{proof}

The meridional marking is an essential part of this statement: the same cusped hyperbolic manifold has many Dehn fillings, and the spanning problem depends on the filling meridians. Reversing all link orientations leaves $\cA$ unchanged, since it reverses the orientation of every competing surface; reversing only some of them, on the other hand, can change $\cA$ (Remark~\ref{rem:orientation-dependence}). Two further invariance properties, under orientation-reversing homeomorphisms of $Y$ and under change of the ambient manifold for knots in integral homology spheres, are recorded in the following remark.

\begin{remark}\label{rem:further-invariance}
(1) The orientation of $Y$ plays no role in the Seifert condition $\partial\overline\Sigma=L$: if the ambient orientation is reversed, the oriented meridians and the signs of intersection with them change together. Hence Proposition~\ref{prop:invariance} holds for every homeomorphism of pairs preserving the link orientations, whether or not it preserves the orientation of $Y$. In the proof, the isometry then reverses the oriented meridians, but it still carries ideal Seifert surfaces of $(Y,L)$ to ideal Seifert surfaces of $(Y',L')$, since it preserves the oriented boundary condition. In particular a link and its mirror image have the same invariant, so $\cA$ does not detect chirality.

(2) Let $K$ be a knot in an integral homology sphere $Y$, with hyperbolic complement $M$. Then $\cA(Y,K)$ depends only on $M$. Indeed, $H_1(M;\Z)\cong\Z$ is generated by the meridian class, and the preferred longitude $\lambda$ is null-homologous in $M$. If $\mu'$ is any simple closed curve on a cusp torus with $[\mu']=\pm[\mu]$ in $H_1(M;\Z)$, then, as in the proof of Lemma~\ref{lem:move-meridian}, the compactly supported Thom forms satisfy $\eta_{\mu'}\mp\eta_\mu=d\beta$ with $\beta$ compactly supported, because $H^2_c(M;\R)\cong H_1(M;\R)$. Thus $T(\eta_{\mu'})=\pm T(\eta_\mu)$ for every locally integral cycle $T$, and the admissible class $\cC$ in the proof of Theorem~\ref{thm:main} is determined, up to the involution $T\mapsto-T$, by a generator of $H_1(M;\Z)$. Since $\cA(Y,K)$ is the least mass in $\cC$, it is an invariant of $M$. For example, if $Y=S^3_{1/n}(J)$ is obtained by $1/n$-surgery on a hyperbolic knot $J\subset\Sthree$ and $K$ is the core of the surgery solid torus, then $\cA(Y,K)=\cA(\Sthree,J)$. For knots in $\Sthree$ the complement determines the knot \cite{GordonLuecke1989}.
\end{remark}

\subsection{Euler characteristic and finite topological data}
Suppose a global minimizer has $c$ components. Let $g_a$ and $b_a$ be the genus and number of ends of its $a$th component, and put
\[
 G=\sum_{a=1}^c g_a,\qquad \sum_{a=1}^c b_a=m.
\]
Then
\begin{equation}\label{eq:euler-components}
 -\chi(\Sigma_*)=2G+m-2c.
\end{equation}

\begin{corollary}\label{cor:topology-bound}
Every global minimizer satisfies
\begin{equation}\label{eq:global-area-euler}
 \pi(2G+m-2c)<\cA(Y,L)\le2\pi(2G+m-2c).
\end{equation}
There are only finitely many possible abstract topological types of global minimizers for a fixed pair $(Y,L)$.
\end{corollary}

\begin{proof}
Sum Proposition~\ref{prop:area-euler} over the finitely many components and use \eqref{eq:euler-components}. In particular,
\[
 2G<\frac{\cA(Y,L)}{\pi}+2c-m
 \le\frac{\cA(Y,L)}{\pi}+m.
\]
Thus $G$ is bounded, while $1\le c\le m$ and every $b_a\ge1$ with sum $m$. Only finitely many lists of genera and numbers of ends are possible, up to permutation.
\end{proof}

Proposition~\ref{prop:invariance} and Corollary~\ref{cor:topology-bound} together prove Theorem~\ref{thm:invariance-intro}. Note that the finiteness concerns abstract surface topology only: we do not claim that there are finitely many minimizers, or finitely many isotopy classes of them.

\subsection{Conditions forcing connectedness}
Each connected component of a Seifert surface spans a sublink. Connectedness of the minimizers can therefore be forced by homological conditions on sublinks and, for links in $\Sthree$, by the Alexander polynomial.

\begin{proposition}\label{prop:homology-connected}
Let $\Sigma_*$ be a global minimizer. Its connected components determine a partition
\[
 \{1,\ldots,m\}=I_1\sqcup\cdots\sqcup I_c
\]
such that
\begin{equation}\label{eq:partition-null}
 \sum_{i\in I_a}[K_i]=0\quad\text{in }H_1(Y;\Z)
 \qquad(1\le a\le c).
\end{equation}
If no proper nonempty sublink is null-homologous, every global minimizer is connected.
\end{proposition}

\begin{proof}
The $a$th component compactifies to an oriented surface whose boundary is exactly the sublink indexed by $I_a$. Its boundary is null-homologous in $Y$, giving \eqref{eq:partition-null}. If $c>1$, each $I_a$ is proper and nonempty, contradicting the additional hypothesis.
\end{proof}

For example, if a two-component link satisfies $[K_1]=a$ and $[K_2]=-a$ for a nonzero class $a$, its total class vanishes and every global minimizer is connected. This includes torsion classes as well as classes of infinite order.

For links in $\Sthree$ we use the one-variable Alexander polynomial, computed from a Seifert matrix $V$ of a connected Seifert surface as $\det(tV-V^{\mathsf T})$, up to units \cite{Rolfsen1976}.

\begin{lemma}\label{lem:alexander-connected}
If an oriented link $L\subset\Sthree$ bounds a disconnected compact embedded oriented surface without closed components, then $\Delta_L(t)\equiv0$.
\end{lemma}

\begin{proof}
Connect the components of the surface by tubes along a tree to obtain a connected Seifert surface $F$. Let $a$ be a meridian of one of these tubes. Compressing along its meridian disk separates $F$ into two surfaces, each with nonempty link boundary. Thus $a$ is a separating curve on $F$ whose homology class is nonzero and primitive: it is the sum of the boundary classes on one proper nonempty side.

The meridian disk has interior disjoint from $F$. One normal push-off of $a$ therefore bounds a disk disjoint from $F$, so the corresponding Seifert pairing with any class is zero. Since $a$ is separating, its algebraic intersection with every class in $H_1(F;\Z)$ is zero. The identity relating the two Seifert pairings to the intersection form shows that both pairings involving $a$ vanish. Extend $[a]$ to an integral basis. The resulting Seifert matrix has a zero row and zero column. Therefore $\det(tV-V^{\mathsf T})=0$.
\end{proof}

\begin{corollary}\label{cor:alexander}
If $L\subset\Sthree$ is an oriented hyperbolic link with $\Delta_L(t)\not\equiv0$, then every global minimizer is connected.
\end{corollary}

\begin{proof}
By Theorem~\ref{thm:main}, a disconnected minimizer would compactify to a disconnected smooth Seifert surface, which is excluded by Lemma~\ref{lem:alexander-connected}.
\end{proof}

For a two-component link in $\Sthree$, the condition $\lk(K_1,K_2)\ne0$ is another direct criterion: if the two components bounded disjoint surfaces, $K_2$ would be disjoint from a Seifert surface of $K_1$, and the linking number would vanish.

\subsection{Connected competitors and thin tubes}
Thin tubes join components at an arbitrarily small cost in area, so restricting to connected competitors does not change the infimum, although it may change whether the infimum is attained.

\begin{proposition}\label{prop:tubes}
Suppose $[L]=0$. The infimum over connected ideal Seifert surfaces equals $\cA(Y,L)$. It is attained if and only if at least one global minimizer is connected.
\end{proposition}

\begin{proof}
Let $\Sigma_*$ be a global minimizer with $c$ components. We may choose $c-1$ compact arcs with endpoints on the surface, interiors disjoint from the surface and the link, and joining the components along a tree.

Such arcs exist because the complement of a compact embedded surface all of whose components have boundary is connected: at any crossing of a path with a surface component, a detour along a thin collar to a boundary component and around its edge removes the crossing. Each component has such an edge, disjoint collars avoid the other components, and the same observation applies after compactifying the ends. The endpoints of the arcs can be chosen on the normal sides that make the resulting tubes compatible with the orientations.

All the arcs lie in a compact region where the metric is smooth. Insert tubes of radius $\eps$ along them, remove the endpoint disks, and smooth the seams. The tube areas are $O(\eps)$ and the local disk and smoothing terms tend to zero. This gives connected admissible surfaces $\Sigma_\eps$ with
\[
 \Area(\Sigma_\eps)\longrightarrow\Area(\Sigma_*)=\cA(Y,L).
\]
The connected family is a subfamily of $\cS(Y,L)$, so its infimum is at least $\cA(Y,L)$; the displayed limit gives the reverse inequality. Any connected surface attaining that value is a global minimizer, and the converse is immediate.
\end{proof}

In Example~\ref{ex:six-chain} the infimum over connected surfaces is approached by such tubes and is never attained in that family.

\section{Area bounds for links and genus estimates for knots}\label{sec:genus}

\subsection{Comparison with Euler characteristic}
We first prove Theorem~\ref{thm:link-comparison-intro}. Let $X$ be the
compact exterior of $L$. A disk component of a Seifert surface, truncated
in $X$, would give a compressing disk for a cusp torus. An annulus
component would join two distinct cusp tori, since $F$ has just one
boundary curve at each $K_i$. Its two boundary curves have longitudinal
degree one. The annulus would make nontrivial elements of two distinct
peripheral subgroups conjugate in $\pi_1(M)$, which is impossible since
a nontrivial parabolic element has a unique fixed point and distinct cusps
represent distinct orbits of parabolic fixed points. Thus every component
has negative Euler characteristic. The maximum $\chi_L$ exists because the
family is nonempty and its Euler characteristics are integers bounded above.

\begin{proof}[Proof of Theorem~\ref{thm:link-comparison-intro}]
Let $\Sigma_*$ realize $\cA(Y,L)$. Its compactification is a Seifert
surface, so $\chi(\Sigma_*)\le\chi_L<0$. Summing the strict lower bound of
Proposition~\ref{prop:area-euler} over its components gives
\[
 \cA(Y,L)>\pi|\chi(\Sigma_*)|\ge\pi|\chi_L|.
\]

For the upper bound, choose $F=\bigsqcup_{j=1}^{k} F_j$ with
$\chi(F)=\chi_L$. Write $F_j^\circ=F_j\setminus\partial F_j$ and truncate
the collars of these interiors to obtain a surface in $X$. The resulting
union is incompressible. A compression would increase its Euler characteristic
by two. Any closed component split off by the compression has positive
genus, since the compressing curve is essential. Discarding such a
component leaves a surface with the same boundary and still larger Euler
characteristic. Extending its collars would contradict maximality.

Each $F_j$ is incompressible in $X$ itself. Indeed, a compressing disk for
one component can be put in general position with respect to the others.
Intersection circles inessential on the other sheets can be removed by
surgery on the disk, choosing an innermost such circle on a sheet.
If any circles remain, an innermost one on the disk compresses the union.
A disk disjoint from the other sheets would itself compress the union.
Furthermore, a meridian at a boundary component of $F_j$ meets its
interior algebraically once, so that interior is nonseparating in $M$.

By the existence theorem of Collin, Hauswirth, Mazet, and Rosenberg
\cite[Theorem~10]{CHMR2017}, each $F_j^\circ$ is properly isotopic in
$M$ to an embedded least-area minimal surface $S_j$. The index condition
in the corrected cusp maximum principle \cite{CHMR2019} holds for the
stable surfaces used in this existence argument. Orient $S_j$ by the
isotopy. For each $i$, precisely one of the $F_j^\circ$ meets $\mu_i$
algebraically once, and the others have intersection number zero.
These numbers are preserved by proper isotopy. Hence
$T=\sum_j\llbr{S_j}$ is a locally integral cycle with
$T(\eta_i)=1$ for all $i$. Its mass is finite by
Theorem~\ref{thm:ends} and the Gauss equation. Since the least mass under
these period conditions is $\cA(Y,L)$ by Section~\ref{sec:existence},
\begin{align*}
 \cA(Y,L)&\le\Mass(T)\le\sum_j\Area(S_j)\\
 &=-2\pi\chi_L-\frac12\sum_j\int_{S_j}|B|^2\,dA
 \le 2\pi|\chi_L|.
\end{align*}
The current $T$ is an admissible competitor even if distinct $S_j$
intersect.

Finally, if $F^\circ$ is a connected fiber up to proper isotopy, its
fundamental group is a nontrivial normal subgroup of the lattice
$\pi_1(M)$. Its limit set is the entire sphere at infinity
\cite{MatsuzakiTaniguchi1998}. The least-area representative therefore
cannot be totally geodesic, since the limit set of its group would then
lie in a round circle. Its curvature integral in the preceding inequality
is positive.
\end{proof}

\begin{remark}\label{rem:LA-norm}
Write $x$ for the Thurston norm \cite{ThurstonNorm1986}, viewed by
Poincar\'e--Lefschetz duality as a norm on $H^1(X;\R)$, and let
$\mathscr H_L$ be the set of compatible integral classes in
Proposition~\ref{prop:compatible-classes}. Then
\[
                  |\chi_L|=\min_{\phi\in\mathscr H_L} x(\phi).
\]
Indeed, a Seifert surface supplies a compatible class of norm at most
$-\chi(F)$. Conversely, fix a norm-minimizing oriented surface dual to
$\phi\in\mathscr H_L$. Cap inessential boundary circles with disks on the
boundary tori, starting with innermost circles, and push the caps slightly
into $X$. On each torus the remaining boundary curves are parallel.
Join adjacent oppositely oriented curves by annuli in a collar until all
remaining curves have the same orientation. Neither operation increases
the Thurston complexity $\sum_a\max\{0,-\chi(S_a)\}$, where the $S_a$
are the components of the resulting surface. The algebraic intersection
with $\mu_i$ is one, so on the $i$th torus exactly one curve remains, of
longitudinal degree one. Discard closed components and extend the remaining
surface by annuli to the filling cores. This gives an oriented Seifert
surface with $-\chi(F)\le x(\phi)$. Discarding a closed component may
change $\phi$, but preserves all meridional periods, as required here.

When $H^1(Y;\Z)=0$, $\mathscr H_L$ consists of a single class. In general
the comparison is with the minimum over the affine set
\eqref{eq:affine-classes}. For the least-area norm and the Thurston norm
of closed surfaces, see \cite[Section~3]{BrockDunfield2017}
and \cite{Han2024}.
\end{remark}

\subsection{Knots and fiber classes}
Let $K\subset Y$ be a null-homologous knot with hyperbolic complement
and let $g_0=g_Y(K)$ be its Seifert genus. Every Seifert surface is
connected and has one boundary component, so $\chi_K=1-2g_0$ and $g_0\ge1$.

\begin{proposition}\label{prop:genus-bound}
Every global minimizer has genus $g_*$ satisfying
\begin{equation}\label{eq:genus-bound}
 g_0\le g_*\le2g_0-1.
\end{equation}
Moreover,
\begin{equation}\label{eq:knot-area-bounds}
 \pi(2g_*-1)<\cA(Y,K)\le2\pi(2g_0-1).
\end{equation}
In particular, every global minimizer has minimum genus when $g_0=1$.
\end{proposition}

\begin{proof}
A global minimizer $\Sigma_*$ has one end by Theorem~\ref{thm:main}.
Applying Proposition~\ref{prop:area-euler} to $\Sigma_*$ and
Theorem~\ref{thm:link-comparison-intro} to $K$ gives
\[
 \pi(2g_*-1)<\Area(\Sigma_*)=\cA(Y,K)\le2\pi(2g_0-1).
\]
Hence $2g_*-1<4g_0-2$, and integrality gives $g_*\le2g_0-1$.
The compactification of $\Sigma_*$ is a Seifert surface, so $g_*\ge g_0$.

We shall also use the comparison surface in this case. For any
minimum-genus Seifert surface $F_0$, the preceding proof of
Theorem~\ref{thm:link-comparison-intro} gives a least-area minimal surface
$S_0$ properly isotopic to $F_0\setminus K$. Its unique end has longitudinal
degree one, so Lemma~\ref{lem:graphical-compactification} gives
$S_0\in\cS(Y,K)$.
\end{proof}

\begin{proposition}\label{prop:fibered-strict}
In the setting of Proposition~\ref{prop:genus-bound}, suppose that some minimum-genus Seifert surface $F_0$ of $K$ has interior isotopic to a fiber of a fibration $M\to S^1$. Then
\[
 \cA(Y,K)<2\pi(2g_0-1).
\]
This applies to every fibered hyperbolic knot in $\Sthree$.
\end{proposition}

\begin{proof}
Apply the strict case of Theorem~\ref{thm:link-comparison-intro} with
$\chi_K=1-2g_0$. For a fibered knot in $\Sthree$, the fiber realizes the
Seifert genus \cite{BurdeZieschang2003}.
\end{proof}

For the figure-eight knot, the genus estimate identifies the isotopy class of every global minimizer.

\begin{corollary}\label{cor:figure-eight}
Let $K=4_1\subset\Sthree$ be the figure-eight knot, with the complete finite-volume metric of sectional curvature $-1$ on its complement and the cusp-compatible smooth filling of Theorem~\ref{thm:main}. Then
\begin{equation}\label{eq:figure-eight-area}
 2\sqrt{3}\le\cA(\Sthree,4_1)<2\pi.
\end{equation}
Every global minimizer is a connected, properly embedded, two-sided stable minimal once-punctured torus, isotopic to the fiber of the fibration of $\Sthree\setminus4_1$, and adjoining $K$ gives a compact smooth genus-one Seifert surface. Moreover $\cA(\Sthree,4_1)$ is the least area of an ideal Seifert surface isotopic to the fiber; it equals the area of the least-area minimal punctured torus of \cite[Theorem~10 and Section~7]{CHMR2017}.
\end{corollary}

\begin{proof}
The figure-eight knot has Seifert genus one and is fibered. By
Propositions~\ref{prop:genus-bound} and~\ref{prop:fibered-strict}, every
global minimizer is a once-punctured torus and $\cA(\Sthree,4_1)<2\pi$.
Every minimum-genus Seifert surface of a fibered knot in $\Sthree$ is
isotopic to its fiber \cite{BurdeZieschang2003}. Hence a global minimizer
realizes the least area in the fiber class as well. Conversely, the
least-area representative in that class given by \cite[Theorem~10]{CHMR2017}
has one end of longitudinal degree one and belongs to $\cS(\Sthree,4_1)$
by Lemma~\ref{lem:graphical-compactification}. The two minima coincide.
The strict upper bound for that representative was already observed in
\cite[Section~7]{CHMR2017}.

For the lower bound, let $\lambda$ be the preferred longitude. A deep
horospherical slice of a global minimizer represents $\lambda$ up to
orientation. Indeed, it has longitudinal degree one and bounds the
truncated surface in the exterior, where the meridian generates first
homology. Choose an embedded horocusp whose base torus is transverse
to the minimizer. Applying Lemma~\ref{lem:tail-area} at $s=0$ to the
whole intersection with this horocusp bounds its area below by the flat
length of $\lambda$ on the base torus. Such horocusps exhaust the maximal
cusp, since regular heights have full measure. In the normalization
of \cite[Section~3]{HowieEtAl2026} the limiting horosphere has Euclidean
height one and the longitude acts by a translation of modulus
$|2+4\omega|=2\sqrt{3}$, where $\omega=(-1+\sqrt{-3})/2$.
This proves the lower bound in \eqref{eq:figure-eight-area}.
\end{proof}

Part of the argument for the figure-eight knot extends to every hyperbolic knot of genus one.

\begin{remark}\label{rem:genus-one}
Collin, Hauswirth, Mazet, and Rosenberg ask for the area of the minimal punctured torus in the figure-eight complement \cite[Section~7]{CHMR2017}. By Corollary~\ref{cor:figure-eight}, this area is the invariant $\cA(\Sthree,4_1)$. More generally, let $K$ be a hyperbolic knot with $g_0=1$. By Proposition~\ref{prop:genus-bound}, every global minimizer is a minimum-genus Seifert surface. For hyperbolic knots in $\Sthree$ there are only finitely many isotopy classes of minimum-genus Seifert surfaces; see \cite{JohnsonPelayoWilson2014} and the references there. Hence $\cA(\Sthree,K)$ is the minimum, over these finitely many classes, of the least area of an ideal Seifert surface in the class. By Proposition~\ref{prop:genus-one-criterion}, this minimum equals $2\pi$ exactly when each of these classes contains a totally geodesic surface; for $4_1$ it is smaller.
\end{remark}

In higher genus, minimum genus of the global minimizers is forced by a single competitor of sufficiently small area.

\begin{corollary}\label{cor:genus-threshold}
If there is a finite-area competitor $F\in\cS(Y,K)$ satisfying
\begin{equation}\label{eq:genus-threshold}
 \Area(F)\le\pi(2g_0+1),
\end{equation}
then every global minimizer has genus $g_0$. More generally, every finite-area competitor gives the strict bound
\[
 g_*<\frac{\Area(F)}{2\pi}+\frac12.
\]
For the surface $S_0$ in the proof of Proposition~\ref{prop:genus-bound}, a sufficient condition is
\begin{equation}\label{eq:curvature-threshold}
 \int_{S_0}|B|^2\,dA\ge2\pi(2g_0-3).
\end{equation}
\end{corollary}

\begin{proof}
Proposition~\ref{prop:area-euler} and global minimality give
\[
 \pi(2g_*-1)<\Area(\Sigma_*)\le\Area(F).
\]
This proves the general bound. If $g_*\ge g_0+1$, the left side is at least $\pi(2g_0+1)$, contradicting \eqref{eq:genus-threshold}; since $g_*\ge g_0$, equality with $g_0$ follows. Finally, write $I_0=\int_{S_0}|B|^2\,dA$. The identity
\[
 \Area(S_0)=2\pi(2g_0-1)-\tfrac12 I_0
\]
shows that \eqref{eq:curvature-threshold} is equivalent to \eqref{eq:genus-threshold} for this choice of $F$.
\end{proof}

\subsection{Fixing a larger genus}
Existence with no genus constraint does not imply existence in every fixed genus. Define
\[
 a_g(Y,K)=\inf\{\Area(\Sigma):\Sigma\in\cS(Y,K),\ g(\Sigma)=g\},
 \qquad g\ge g_0.
\]
The family is nonempty for every such $g$, since small handles can be added in a compact ball.

By Corollary~\ref{cor:topology-bound} and Proposition~\ref{prop:genus-bound}, the genera of global minimizers form a nonempty finite set. Let $g_{\min}$ and $g_{\max}$ be its least and largest elements, so that
\[
 g_0\le g_{\min}\le g_{\max}\le2g_0-1 .
\]

\begin{proposition}\label{prop:fixed-genus}
The sequence $a_g(Y,K)$ is nonincreasing, and
\begin{equation}\label{eq:plateau}
 a_g(Y,K)=\cA(Y,K)\qquad\text{for all }g\ge g_{\min}.
\end{equation}
For $g\ge g_{\min}$, the infimum $a_g(Y,K)$ is attained if and only if some global minimizer has genus $g$. In particular, $a_g(Y,K)$ is not attained for any $g>g_{\max}$, hence for any $g\ge2g_0$.
\end{proposition}

\begin{proof}
Given a finite-area competitor of genus $g$, attach a handle in a compact ball with area cost tending to zero. More explicitly, remove two small disks and join their boundary circles by an oriented tube along a short arc in the complement. The metric is uniformly smooth on the chosen ball; as the tube radius and the endpoint disks shrink, the added area tends to zero. This increases genus by one, leaves the end unchanged, and gives
\[
 a_{g+1}(Y,K)\le a_g(Y,K).
\]
Starting from a global minimizer of genus $g_{\min}$ and adding finitely many such handles proves $a_g\le\cA$ for $g\ge g_{\min}$. The reverse inequality $a_g\ge\cA$ holds for every $g$ by the definition of $\cA$, giving \eqref{eq:plateau}.

Let $g\ge g_{\min}$. If $\Sigma\in\cS(Y,K)$ has genus $g$ and $\Area(\Sigma)=a_g=\cA$, then $\Sigma$ is a global minimizer of genus $g$. Conversely, a global minimizer of genus $g$ has area $\cA=a_g$. The last assertion follows from $g_{\max}\le2g_0-1$.
\end{proof}

The construction exhibits minimizing sequences of fixed genus in which the extra handles have vanishing area. For the analogous failure of attainment at prescribed genus in the classical Plateau problem, see \cite[Theorem~4]{HardtSimon1979Announcement}.

\section{Thrice-punctured spheres and exact values}\label{sec:pants}
The area of a minimal thrice-punctured sphere is fixed by rigidity. Together with the strict stability bound of Proposition~\ref{prop:area-euler}, this fact determines the global minimum for three-component links bounding a pair of pants and for six-component links bounding two such surfaces. We first recall the rigidity input and give a calibration proof in the embedded case. The last subsection treats once-punctured tori in totally geodesic isotopy classes.

Throughout, $N$ denotes a complete orientable hyperbolic $3$-manifold of finite volume. Let
\[
 \Gamma_2=\left\langle
 \begin{pmatrix}1&2\\0&1\end{pmatrix},
 \begin{pmatrix}1&0\\-2&1\end{pmatrix}
 \right\rangle\subset\mathrm{PSL}(2,\R),
\]
the image of the principal congruence subgroup of level two. It is free of rank two, torsion-free, of index six in $\mathrm{PSL}(2,\Z)$, and $\mathbb H^2/\Gamma_2$ is a thrice-punctured sphere of area $6\cdot\pi/3=2\pi$, the complete hyperbolic structure on that surface; see, e.g., \cite{Katok1992}. In its standard presentation, the two generators and their product are the three peripheral classes, and all three are parabolic.

\subsection{Peripheral holonomy and rigidity}

\begin{lemma}\label{lem:pants-group}
Let $\Sigma\subset N$ be a properly embedded surface homeomorphic to a thrice-punctured sphere. Suppose that each end of $\Sigma$ lies in a cusp of $N$ and, after truncation, meets every deep horotorus in a single simple closed curve that is essential in the horotorus. Then $\pi_1(\Sigma)\to\pi_1(N)$ is injective, and its image is conjugate in $\mathrm{PSL}(2,\mathbb C)$ to $\Gamma_2$.
\end{lemma}

\begin{proof}
Truncate $N$ at heights beyond which the ends are as stated, and let $\Sigma^c$ be the resulting compact pair of pants, properly embedded and two-sided in the compact truncation. Each boundary curve of $\Sigma^c$ represents a nonzero lattice element of its cusp, and since the peripheral subgroups of $N$ are rank-two parabolic groups, such an element is a nontrivial parabolic isometry. If $\pi_1(\Sigma)\to\pi_1(N)$ were not injective, the loop theorem would give a compressing disk whose boundary is an essential simple closed curve in $\Sigma^c$. Every essential simple closed curve in a pair of pants is parallel to a boundary component, so this curve would be freely homotopic to a nonzero peripheral element, which is nontrivial in $\pi_1(N)$. This contradiction proves injectivity.

Choose generators $a,b$ of $\pi_1(\Sigma)$ represented by loops around two of the ends, with $ab$ representing a loop around the third end, inverted. By the first paragraph, $a$, $b$, and $ab$ are nontrivial parabolic elements of $\pi_1(N)\subset\mathrm{PSL}(2,\mathbb C)$. Their fixed points are distinct: otherwise $a$ and $b$ would lie in the stabilizer of a parabolic fixed point, which in the torsion-free finite-volume group $\pi_1(N)$ is a rank-two abelian group, and $a$ and $b$ would commute, contradicting injectivity on the free group $\pi_1(\Sigma)$.

Conjugate so that $a$ fixes $\infty$ and $b$ fixes $0$. Then $a=\pm\begin{pmatrix}1&\tau\\0&1\end{pmatrix}$ with $\tau\ne0$; conjugating further by a diagonal matrix, which preserves $0$ and $\infty$, we may assume $\tau=2$. Thus $b=\pm\begin{pmatrix}1&0\\ c&1\end{pmatrix}$ with $c\ne0$, and
\[
 ab=\pm\begin{pmatrix}1+2c&2\\ c&1\end{pmatrix},\qquad
 \operatorname{tr}(ab)=\pm(2+2c).
\]
Since $ab$ is parabolic, $(2+2c)^2=4$, so $c=0$ or $c=-2$. The first value is excluded, hence $c=-2$, and the image of $\pi_1(\Sigma)$ is $\Gamma_2$.
\end{proof}

Collin, Hauswirth, Mazet, and Rosenberg prove the following result for
proper immersions \cite[Theorem~D]{CHMR2017}. We include a short area
argument for the embedded case used here.

\begin{theorem}[Collin--Hauswirth--Mazet--Rosenberg]\label{thm:pants-tg}
A proper minimal immersion of a thrice-punctured sphere in $N$ is totally
geodesic and $\pi_1$-injective. Its induced metric has area $2\pi$.
\end{theorem}

\begin{proof}[Alternative proof in the embedded case]
Let $\Sigma$ be an embedded minimal thrice-punctured sphere. Its ends
satisfy Lemma~\ref{lem:embedded-cusp-graph}, so Lemma~\ref{lem:pants-group}
identifies its fundamental group with $\Gamma=\Gamma_2$. This group
preserves a plane $P\subset\mathbb H^3$. Let $\widetilde\Sigma$ denote the lift of $\Sigma$ to
$\mathbb H^3/\Gamma$ and $\rho$ the nearest-point projection of this
cover to $P/\Gamma$. In Fermi coordinates
$(p,s)$ the ambient metric is $ds^2+\cosh^2(s)g_{P/\Gamma}$.
Consequently $\rho^*dA_{P/\Gamma}$ is a closed form of comass
$\cosh^{-2}(s)\le1$.

The restriction of $\rho$ to $\widetilde\Sigma$ is proper of absolute
degree one. Indeed, the three peripheral subgroups correspond to the
three distinct cusps of $P/\Gamma$. At one such cusp, choose upper
half-space coordinates with height $y$, the peripheral translation in
the $x$ direction and $P=\{z=c\}$. By Lemma~\ref{lem:embedded-cusp-graph}
the lifted end modulo its primitive period has equation $z=u(x,y)$,
with $u$ bounded and $Du\to0$. The projection in these coordinates is
\[
 (x,y)\longmapsto \bigl(x,\sqrt{y^2+(u(x,y)-c)^2}\bigr).
\]
For large $y$ its second coordinate increases strictly with $y$ and
equals $y+O(1/y)$ uniformly in $x$. Thus the end covers a deep
neighborhood of the corresponding cusp once. The same holds at the other
two ends, and the remaining compact piece has compact image. This proves
properness and the degree assertion.

Orient $P/\Gamma$ so that the degree is one. The degree formula and the
Gauss equation now give
\[
 2\pi=\Area(P/\Gamma)=\int_{\widetilde\Sigma}\rho^*dA_{P/\Gamma}
 \le\Area(\Sigma)
 =2\pi-\tfrac12\int_\Sigma |B|^2\,dA .
\]
The pulled-back form is integrable since its comass is at most one and
$\Sigma$ has finite area. Hence $B$ vanishes identically.
\end{proof}

\begin{remark}\label{rem:pants-tg}
The image of a totally geodesic thrice-punctured sphere is determined by
its surface group up to conjugacy in $\pi_1(N)$. The limit circle of the
group bounds a unique plane in $\mathbb H^3$. More generally,
\cite[Proposition~6]{CHMR2017} gives equality of the images of two
homotopic proper minimal immersions when one is totally geodesic.
\end{remark}

\begin{corollary}\label{cor:pants-components}
Let $\Sigma_*$ be a global minimizer for any pair $(Y,L)$ as in Theorem~\ref{thm:main}. Every component of $\Sigma_*$ homeomorphic to a thrice-punctured sphere is totally geodesic and has area exactly $2\pi$. Every other component $\Sigma_a$ has area greater than $\pi|\chi(\Sigma_a)|$.
\end{corollary}

\begin{proof}
Each component is a properly embedded minimal surface. Apply Theorem~\ref{thm:pants-tg} to the pants components and Proposition~\ref{prop:area-euler} to the others.
\end{proof}

\subsection{Three-component links}

\begin{theorem}\label{thm:exact}
Let $L=K_1\cup K_2\cup K_3$ be an oriented three-component link in $Y$ as in Theorem~\ref{thm:main}, with $[L]=0$.
\begin{enumerate}
 \item If $L$ bounds a smooth Seifert surface homeomorphic to a pair of pants, then $\cA(Y,L)=2\pi$. The global minimizers are exactly the totally geodesic thrice-punctured spheres in $M$ that belong to $\cS(Y,L)$. Each of them is connected, with one end at each component of $L$, and every proper isotopy class of pair-of-pants Seifert surfaces contains exactly one of them.
 \item If $L$ bounds no such surface, then $\cA(Y,L)>3\pi$.
\end{enumerate}
\end{theorem}

\begin{proof}
Let $\Sigma_*$ be a global minimizer, with $c$ components and total
genus $G$. Since it has three ends,
$-\chi(\Sigma_*)=2G+3-2c$ is odd. Every component has negative Euler
characteristic by Proposition~\ref{prop:area-euler}. Thus either
$-\chi(\Sigma_*)=1$, in which case $c=1$ and $\Sigma_*$ is a
thrice-punctured sphere, or $-\chi(\Sigma_*)\ge3$. In the latter case
Corollary~\ref{cor:topology-bound} gives $\cA(Y,L)>3\pi$. This proves
(2), since the compactification of a minimizer of the first type is a
pair of pants.

Suppose now that $F$ is a pair-of-pants Seifert surface. Its boundary
curves on truncation are essential in their respective tori, so
Lemma~\ref{lem:pants-group} shows that $F^\circ$ is incompressible.
Adams' theorem \cite{Adams1985} gives an embedded totally geodesic
surface $T$ properly isotopic to $F^\circ$. Its ends run once
longitudinally at the prescribed cusps and compactify smoothly by
Lemma~\ref{lem:graphical-compactification}. Thus $T\in\cS(Y,L)$ and
$\cA(Y,L)\le\Area(T)=2\pi$. The preceding dichotomy forces $\Sigma_*$
to be a thrice-punctured sphere. Theorem~\ref{thm:pants-tg} now gives
$\Area(\Sigma_*)=2\pi$ and total geodesicity. Conversely, every totally
geodesic thrice-punctured sphere in $\cS(Y,L)$ realizes this value.
Applying Adams' theorem in each proper isotopy class gives existence there,
and uniqueness follows from Remark~\ref{rem:pants-tg}.
\end{proof}

\begin{remark}\label{rem:exact-gap}
Theorem~\ref{thm:exact} shows that $2\pi$ is the least value of $\cA$ over all three-component links in all closed orientable $3$-manifolds, and that the next possible values lie above $3\pi$. It also answers Question~\ref{q:euler-minimum} affirmatively for three-component links that bound a pair of pants: every global minimizer maximizes Euler characteristic among Seifert surfaces.
\end{remark}

\subsection{Pretzel links}
For integers $p,q,r$, the pretzel surface of the pretzel link $P(p,q,r)$ consists of two disks joined by three bands with $p$, $q$, and $r$ half-twists. When $p,q,r$ are all even, the surface is orientable, since the two disks receive coherent orientations across each band. Its Euler characteristic is $2-3=-1$, and it has three boundary components. Thus it is a pair of pants and $P(p,q,r)$ is a three-component link, which we orient as the boundary of this surface. With this orientation the two strands in each band are antiparallel.

\begin{proof}[Proof of Corollary~\ref{cor:pretzel-intro}]
Let $L=P(2a,2b,2c)$ with $a,b,c\ge1$. Its standard diagram is alternating, since all twist regions have the same sign; it is connected and reduced, and it is prime as a diagram. Indeed, no two complementary regions share more than one edge: each bigon inside a twist region shares one edge with each of the two regions on either side of its column, the regions above and below the columns share one edge with each of the three side regions, and there are no other adjacencies along edges. A circle meeting the diagram transversely in two points therefore meets a single edge twice, and bounds a disk containing no crossing. By Menasco's theorem \cite{Menasco1984}, $L$ is prime and nonsplit, and since it is not a two-braid link, having three components, its complement is hyperbolic.

The pretzel surface is a smooth pair-of-pants Seifert surface for the oriented link $L$. Theorem~\ref{thm:exact}(1) gives $\cA(\Sthree,L)=2\pi$, shows that every global minimizer is a totally geodesic thrice-punctured sphere, and identifies the minimizer in the isotopy class of the pretzel surface.

Each pair of components runs antiparallel through exactly one band, and contributes no crossings elsewhere. A band with $2a$ crossings, all of the same sign for the given orientation, gives linking number $\pm a$. Thus the absolute linking numbers of the three pairs of components are $a$, $b$, and $c$, and the links are distinct for distinct unordered triples.
\end{proof}

\begin{remark}\label{rem:pretzel}
(1) Mirror images have the same invariant (Remark~\ref{rem:further-invariance}), so the same holds for $P(-2a,-2b,-2c)$.

(2) The value $2\pi$ is independent of $(a,b,c)$. Hence $\cA$ does not determine the link or its complement, even within an infinite family of hyperbolic links. The invariant records the least complexity of a spanning surface, measured geometrically, rather than the geometry of the complement.

(3) The same conclusion holds for every three-component link in $\Sthree$ that bounds an embedded pair of pants, possibly with knotted or twisted bands, provided its complement is hyperbolic. For links in other manifolds, Theorem~\ref{thm:exact} applies to fillings of any three-cusped hyperbolic manifold containing an embedded thrice-punctured sphere with one essential boundary curve on each cusp, with filling meridians meeting those curves once.
\end{remark}

\subsection{Links bounding several pairs of pants}\label{subsec:several-pants}
Since the boundary condition in Theorem~\ref{thm:main} is imposed through periods, competitors may be assembled from surfaces that intersect one another. This gives an upper bound for links that split into sublinks bounding pairs of pants, without any disjointness assumption.

\begin{proposition}\label{prop:pants-subadditive}
Let $(Y,L)$ be as in Theorem~\ref{thm:main}, and suppose that $L=L_1\sqcup\cdots\sqcup L_k$, where each $L_j$ has three components and bounds a smooth pair-of-pants Seifert surface $P_j\subset Y$ with $P_j\cap L=L_j$, the orientation of $L_j$ being induced from $L$. The surfaces $P_j$ are not assumed to be disjoint. Then
\[
 \cA(Y,L)\le2\pi k .
\]
Moreover, let $T_j$ be the totally geodesic thrice-punctured sphere in $M$ properly isotopic to $P_j\setminus L_j$. If $\cA(Y,L)=2\pi k$, then $T_1,\ldots,T_k$ are pairwise disjoint, and $T_1\cup\cdots\cup T_k$ is a global minimizer.
\end{proposition}

\begin{proof}
Fix $j$ and put $P_j^\circ=P_j\setminus L_j$. This is a properly embedded thrice-punctured sphere with one end in each cusp of $L_j$. Its peripheral curves are essential. Lemma~\ref{lem:pants-group} and Adams' theorem \cite{Adams1985} give a properly isotopic embedded totally geodesic surface $T_j$ of area $2\pi$. It is unique in its proper isotopy class by Remark~\ref{rem:pants-tg}.

We compute the periods of $\llbr{T_j}$. Algebraic intersection with a compact loop is invariant under proper isotopy, so \eqref{eq:thom-pairing} and Lemma~\ref{lem:move-meridian} give $\llbr{T_j}(\eta_i)=\mu_i\mathbin{\cdot}P_j^\circ$. If $K_i\subset L_j$, this number is one. If $K_i\not\subset L_j$, then $K_i$ is disjoint from the compact surface $P_j$, a sufficiently small meridian of $K_i$ misses $P_j$, and the number is zero. Hence the locally integral cycle
\[
 T=\llbr{T_1}+\cdots+\llbr{T_k}
\]
satisfies $T(\eta_i)=1$ for $1\le i\le m$, and $\Mass(T)\le2\pi k$. Thus $T$ belongs to the class $\cC$ of the proof of Theorem~\ref{thm:main}, whose least mass is $\cA(Y,L)$, and therefore $\cA(Y,L)\le2\pi k$.

Suppose now that $\cA(Y,L)=2\pi k$. Then $T$ has least mass in $\cC$, so it minimizes locally against compactly supported boundaries (Proposition~\ref{prop:period-direct}), and by Proposition~\ref{prop:regularity} its support $T_1\cup\cdots\cup T_k$ is a smooth embedded surface. Two of the surfaces, $T_j$ and $T_l$ with $j\ne l$, are distinct, since their ends lie in different cusps; they cannot be tangent at a common point, because a complete totally geodesic surface is determined by one of its points and its tangent plane there, and a transverse intersection point would contradict the embeddedness of the support. Hence the $T_j$ are pairwise disjoint. Each $T_j$ has three ends, all in the cusps of $L_j$, because $T_j$ is properly isotopic to $P_j^\circ$; by Lemma~\ref{lem:degree} each of these three cusps contains at least one of them, hence exactly one, of longitudinal degree $+1$. By Lemma~\ref{lem:graphical-compactification}, the union $T_1\cup\cdots\cup T_k$ belongs to $\cS(Y,L)$, and its area is $2\pi k=\cA(Y,L)$.
\end{proof}

For six components, the strict area bound for each possible surface topology gives a matching lower bound.

\begin{theorem}\label{thm:six-pants}
Let $L$ be an oriented link with six components, as in Theorem~\ref{thm:main}, with $[L]=0$. Then
\[
 \cA(Y,L)\ge4\pi .
\]
Equality holds if and only if $L$ bounds a smooth Seifert surface consisting of two disjoint pairs of pants, and if and only if $L=L_1\sqcup L_2$, where each $L_j$ bounds a smooth pair-of-pants Seifert surface $P_j$ with $P_j\cap L=L_j$. In this case every global minimizer is the disjoint union of two totally geodesic thrice-punctured spheres. In particular, every global minimizer is disconnected, and it maximizes the Euler characteristic among Seifert surfaces for $L$.
\end{theorem}

\begin{proof}
Let $\Sigma_*$ be a global minimizer, with components $S_1,\ldots,S_c$, and let $g_a$ and $b_a$ be the genus and the number of ends of $S_a$, so that $b_1+\cdots+b_c=6$. Put
\[
 e_a=\Area(S_a)-\frac{2\pi}{3}\,b_a,
 \qquad\text{so that}\qquad
 \Area(\Sigma_*)=4\pi+\sum_{a=1}^ce_a .
\]
By Proposition~\ref{prop:area-euler}, $\chi(S_a)<0$, that is, $2g_a+b_a\ge3$, and $\Area(S_a)>\pi(2g_a+b_a-2)$; by Theorem~\ref{thm:pants-tg}, $\Area(S_a)=2\pi$ if $S_a$ is a thrice-punctured sphere. Hence:
\begin{enumerate}
 \item $e_a=0$ if $(g_a,b_a)=(0,3)$;
 \item $e_a>\pi b_a/3$ if $g_a\ge1$, since then $2g_a+b_a-2\ge b_a$;
 \item $e_a>\pi(b_a-6)/3\ge0$ if $g_a=0$ and $b_a\ge6$;
 \item $e_a>-2\pi/3$ if $(g_a,b_a)=(0,4)$, and $e_a>-\pi/3$ if $(g_a,b_a)=(0,5)$.
\end{enumerate}
If some $S_a$ has type $(0,4)$, the other components have two ends in total. Each of them has at most two ends and negative Euler characteristic, hence positive genus, and by (2) their excesses add up to more than $2\pi/3$; thus $\sum_ae_a>0$. If some $S_a$ has type $(0,5)$, the remaining component has one end and positive genus, and $\sum_ae_a>-\pi/3+\pi/3=0$. Otherwise every excess is nonnegative, and it vanishes only for a thrice-punctured sphere. Therefore $\Area(\Sigma_*)\ge4\pi$, with equality only if $\Sigma_*$ consists of two thrice-punctured spheres. These are totally geodesic by Theorem~\ref{thm:pants-tg}, and by Theorem~\ref{thm:main} the compactification of $\Sigma_*$ is a Seifert surface consisting of two disjoint pairs of pants.

Conversely, if $L=L_1\sqcup L_2$ as in the statement, which is the case in particular when $L$ bounds two disjoint pairs of pants, Proposition~\ref{prop:pants-subadditive} gives $\cA(Y,L)\le4\pi$, hence equality. Every global minimizer then has area $4\pi$, so by the first part it is the disjoint union of two totally geodesic thrice-punctured spheres.

Finally, let $F$ be any Seifert surface with $c'$ components and total genus $G'$. Every component has negative Euler characteristic by the disk and annulus argument in Section~\ref{sec:genus}. Thus $\chi(F)=2c'-2G'-6$ is even and negative, so $\chi(F)\le-2=\chi(\Sigma_*)$.
\end{proof}

\begin{remark}\label{rem:six-pants}
(1) The same count applies to any number of components. Every component $S_a$ of a minimizer satisfies $\Area(S_a)>\pi b_a/2$, so $\cA(Y,L)>\pi m/2$ for every link with $m$ components. If $L=L_1\sqcup\cdots\sqcup L_k$ is as in Proposition~\ref{prop:pants-subadditive} and no global minimizer has a planar component with four or five ends, then all excesses are nonnegative, $\cA(Y,L)=2\pi k$, and every global minimizer is a union of $k$ totally geodesic thrice-punctured spheres. Planar components with four or five ends are thus the only obstruction to a positive answer to Question~\ref{q:many-pants}: for them Proposition~\ref{prop:area-euler} gives only $\Area>2\pi$ and $\Area>3\pi$, which is less than $2\pi/3$ times the number of ends.

(2) The equality case in Proposition~\ref{prop:pants-subadditive} has a purely topological consequence. If a six-component hyperbolic link $L=L_1\sqcup L_2$ is such that each $L_j$ bounds a pair of pants $P_j$ with $P_j\cap L=L_j$, then $L$ bounds two \emph{disjoint} pairs of pants, namely the compactifications of the totally geodesic surfaces $T_1$ and $T_2$, which are properly isotopic to $P_1^\circ$ and $P_2^\circ$.
\end{remark}

The following example shows that the situation of Theorem~\ref{thm:six-pants} occurs in $\Sthree$.

\begin{example}\label{ex:six-chain}
In $\R^3\subset\Sthree$, with coordinates $(x,y,z)$, let $D_1,D_2,D_3$ be the round disks in the plane $\{z=0\}$ whose diameters on the $y$-axis are $[1,10]$, $[2,5]$, and $[6,9]$, and let $D_4,D_5,D_6$ be the round disks in the plane $\{x=0\}$ whose diameters on the $y$-axis are $[3,12]$, $[4,7]$, and $[8,11]$. Consider the planar pairs of pants
\[
 P_1=D_1\setminus(\mathring D_2\cup\mathring D_3),\qquad
 P_2=D_4\setminus(\mathring D_5\cup\mathring D_6),
\]
and let $L=\partial P_1\cup\partial P_2$, oriented as the boundary of $P_1\sqcup P_2$. The two planes meet along the $y$-axis, and there
\[
 P_1\cap\{x=z=0\}=[1,2]\cup[5,6]\cup[9,10],\qquad
 P_2\cap\{x=z=0\}=[3,4]\cup[7,8]\cup[11,12].
\]
Hence $P_1\cap P_2=\emptyset$. Moreover $\partial P_2$ meets $\{z=0\}$ only at $y\in\{3,4,7,8,11,12\}$ and $\partial P_1$ meets $\{x=0\}$ only at $y\in\{1,2,5,6,9,10\}$, so $P_j\cap L=\partial P_j$, and $P_1\sqcup P_2$ is a Seifert surface for $L$ consisting of two disjoint pairs of pants. The six circles form a closed chain, in the cyclic order $\partial D_1,\partial D_4,\partial D_2,\partial D_5,\partial D_3,\partial D_6$: consecutive circles form Hopf links and all other pairs are split.

To determine the hyperbolic structure, compactify the two coordinate
planes to spheres in $\Sthree$. They meet along the compactified
$y$-axis and cut $\Sthree$ into four balls. The boundary of each ball
contains six disjoint semicircles of $L$, one from each $\partial D_j$.
Regard each of these boundary arcs as an ideal vertex labeled $j$.
Equivalently, removing a small regular neighborhood of the arcs gives
the corresponding truncated cell in the link exterior. Figure~\ref{fig:chain-chamber} shows the six arcs on the two
hemispheres of a chamber. Along their common axis the endpoint labels occur in cyclic order
\[
             1,\ 2,\ 4,\ 5,\ 2,\ 3,\ 5,\ 6,\ 3,\ 1,\ 6,\ 4 .
\]

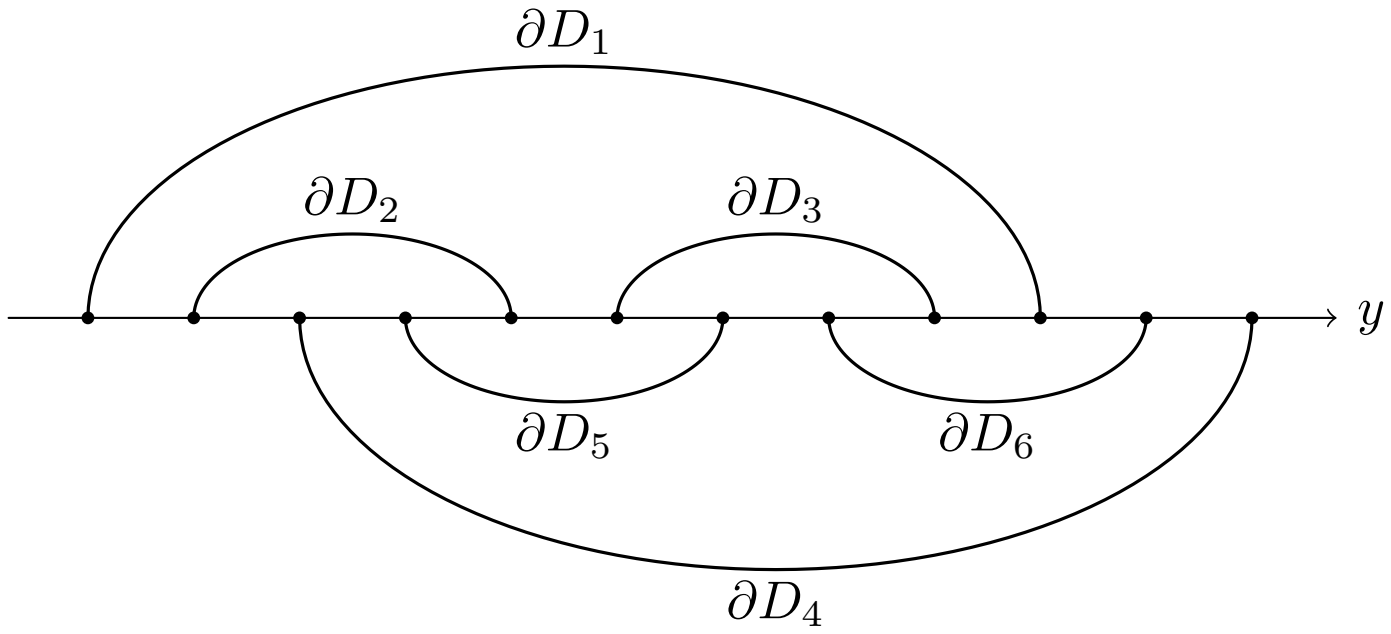
\begin{figure}[htbp]
\centering
\begin{tikzpicture}[x=.70cm,y=.37cm,line cap=round,font=\small]
 \draw[thin,->] (.25,0)--(12.8,0) node[right] {$y$};
 \foreach \a/\b/\j in {1/10/1,2/5/2,6/9/3} {
   \draw[semithick] plot[domain=0:180,samples=75]
      ({(\a+\b)/2-(\b-\a)/2*cos(\x)},{(\b-\a)/2*sin(\x)});
   \node[above,inner sep=2pt] at ({(\a+\b)/2},{(\b-\a)/2}) {$\partial D_{\j}$};
 }
 \foreach \a/\b/\j in {3/12/4,4/7/5,8/11/6} {
   \draw[semithick] plot[domain=0:180,samples=75]
      ({(\a+\b)/2-(\b-\a)/2*cos(\x)},{-(\b-\a)/2*sin(\x)});
   \node[below,inner sep=2pt] at ({(\a+\b)/2},{-(\b-\a)/2}) {$\partial D_{\j}$};
 }
 \foreach \a in {1,...,12} \fill (\a,0) circle[radius=1.2pt];
\end{tikzpicture}
\caption{The two boundary hemispheres of one chamber, unfolded along the
$y$-axis. The upper arcs lie in $z=0$ and the lower arcs in $x=0$.
The marked points have $y$-coordinates $1,\ldots,12$ from left to right.
The axis closes at infinity.}\label{fig:chain-chamber}
\end{figure}

The twelve successive intervals are edges. Tracing the complementary
regions on each hemisphere gives the triangular faces listed below.
\[
 \begin{array}{c|cccc}
  z=0 &(1,6,4)&(2,4,5)&(3,5,6)&(1,2,3)\\
  x=0 &(4,1,2)&(5,2,3)&(6,3,1)&(4,5,6).
 \end{array}
\]
Each ball is therefore an ideal octahedron, with opposite vertex pairs
$(1,5)$, $(2,6)$, and $(3,4)$. Across each coordinate plane the gluing
identifies corresponding labeled faces. Realize all four cells as
regular ideal octahedra with these face isometries. Four dihedral angles
of $\pi/2$ meet around each edge. The symmetric square horospherical
sections match across faces and form a closed flat torus about each link
component. This gives a complete hyperbolic metric of volume
$4v_{\mathrm{oct}}$, where $v_{\mathrm{oct}}$ is the volume of one regular
ideal octahedron. The face pairing is the checkerboard gluing of
Kolpakov and Martelli \cite[Section~1.1]{KolpakovMartelli2013} for the
complement of the minimally twisted six-chain link.

By Theorem~\ref{thm:six-pants}, $\cA(\Sthree,L)=4\pi$, and every global minimizer is the disjoint union of two totally geodesic thrice-punctured spheres. In particular, no global minimizer of $L$ is connected, although, by Proposition~\ref{prop:tubes}, connected ideal Seifert surfaces have areas arbitrarily close to $4\pi$.
\end{example}

\subsection{Alternating links and changes of orientation}

For an alternating link in $\Sthree$, the topological bounds in Theorem~\ref{thm:link-comparison-intro} can be read off a diagram. Recall that if $D$ is a connected reduced alternating diagram of a nonsplit oriented link $L$, with $n$ crossings and $s$ Seifert circles, then the surface produced by Seifert's algorithm has maximal Euler characteristic among connected Seifert surfaces, namely $s-n$, and the Alexander polynomial $\Delta_L$ is nonzero \cite{Crowell1959,Murasugi1958}.

\begin{corollary}\label{cor:alternating-bounds}
Let $L\subset\Sthree$ be an oriented hyperbolic link with $m$ components, given by a connected reduced alternating diagram with $n$ crossings and $s$ Seifert circles. Then every global minimizer is connected, and
\[
 \pi(n-s)<\cA(\Sthree,L)\le2\pi(n-s).
\]
The upper inequality is strict if $L$ is fibered. The genus $g_*$ of every global minimizer satisfies
\[
 n-s\le 2g_*+m-2<2(n-s).
\]
\end{corollary}

\begin{proof}
Since $\Delta_L\not\equiv0$, Lemma~\ref{lem:alexander-connected} shows that every Seifert surface of $L$ is connected, and Corollary~\ref{cor:alexander} shows that every global minimizer is connected. Hence $\chi_L=s-n$, attained by the connected surface of Seifert's algorithm, and Theorem~\ref{thm:link-comparison-intro} gives the bounds. If $L$ is fibered, we apply the strict case of that theorem with $F$ the fiber, which is connected and has maximal Euler characteristic. A connected minimizer with $m$ ends has $-\chi(\Sigma_*)=2g_*+m-2$. The first genus inequality is $\chi(\Sigma_*)\le\chi_L$, and the second follows from $\pi|\chi(\Sigma_*)|<\cA(\Sthree,L)\le2\pi(n-s)$.
\end{proof}

We apply this to the pretzel links with the other orientations. Number the bands of the pretzel surface of $P(2a,2b,2c)$ from $1$ to $3$, with $2a$, $2b$, and $2c$ crossings respectively. Each component of the link runs along exactly two bands, and we write $K_{ij}$ for the component running along bands $i$ and $j$. Up to reversing all components, which does not change $\cA$, the link has four orientations: the pants orientation of Corollary~\ref{cor:pretzel-intro}, and the three orientations obtained from it by reversing one component.

\begin{proposition}\label{prop:pretzel-orientations}
Let $a,b,c\ge1$, and let $L'$ be the link $P(2a,2b,2c)$ with the orientation obtained from the pants orientation by reversing $K_{12}$. Then
\[
 \pi(2a+2b-1)<\cA(\Sthree,L')\le2\pi(2a+2b-1),
\]
and every global minimizer of $L'$ is connected, of genus $g_*$ with
\[
 a+b-1\le g_*\le 2a+2b-2 .
\]
The same holds after reversing $K_{23}$ or $K_{31}$ instead, with $a+b$ replaced by $b+c$ or $a+c$, respectively.
\end{proposition}

\begin{proof}
The unoriented link and its diagram are those of Corollary~\ref{cor:pretzel-intro}, so $L'$ is hyperbolic and the diagram is connected, reduced, and alternating, with $n=2(a+b+c)$ crossings. After reversing $K_{12}$, the two strands of bands $1$ and $2$ are parallel, while those of band $3$ remain antiparallel. In Seifert's algorithm, a twist region with parallel strands is smoothed into two strands that keep their sides, while the antiparallel twist region of band $3$ is smoothed into a cap, a cup, and $2c-1$ small circles. Following the remaining arcs through the top and bottom of the diagram gives exactly two further circles, one through the left strand of band $1$, the right strand of band $2$, and the cap and cup of band $3$, and one through the right strand of band $1$ and the left strand of band $2$. Thus $s=2c+1$ and
\[
 n-s=2a+2b-1 .
\]
Corollary~\ref{cor:alternating-bounds} with $m=3$ gives the area bounds and $2a+2b-1\le2g_*+1<2(2a+2b-1)$, which is the stated range for $g_*$. The other two cases follow by permuting the bands.
\end{proof}

\begin{remark}\label{rem:orientation-dependence}
(1) For the pants orientation, Seifert's algorithm smooths all three antiparallel bands into caps, cups, and small circles, giving $s=2(a+b+c)-1$ and $n-s=1$, in agreement with Corollary~\ref{cor:pretzel-intro}. Thus, of the four orientation classes of $P(2a,2b,2c)$, one has $\cA=2\pi$, while each of the other three has $\cA>3\pi$, and these values tend to infinity with $a+b$, $b+c$, and $a+c$.

(2) All four oriented links have the same complement. For links, therefore, $\cA$ is not an invariant of the complement alone, in contrast with knots in integral homology spheres (Remark~\ref{rem:further-invariance}(2)). The reason is that reversing one meridian changes the admissible class $\cC$ in the proof of Theorem~\ref{thm:main}.

(3) The Borromean rings, oriented as the closure of the braid $(\sigma_1\sigma_2^{-1})^3$, provide another comparison. This closed braid diagram is reduced and alternating, with $n=6$ and $s=3$, and the link is hyperbolic \cite{Menasco1984}. The closure of a homogeneous braid is fibered, with the surface of Seifert's algorithm as fiber \cite{Stallings1978}. Corollary~\ref{cor:alternating-bounds} gives
\[
 3\pi<\cA(\Sthree,\text{Borromean rings})<6\pi,
\]
and every global minimizer is connected, of genus one or two.

(4) For a hyperbolic two-component link with $[L]=0$, a global minimizer has $-\chi=2G+2-2c$. Each component has negative Euler characteristic and at most two ends, so it has positive genus, and hence $-\chi\ge2$. Corollary~\ref{cor:topology-bound} gives $\cA(Y,L)>2\pi$. Together with $\cA(Y,K)>\pi$ for knots and Theorem~\ref{thm:exact} for three components, this shows that $\cA\ge2\pi$ for every hyperbolic link with two or three components, with equality only for three-component links that bound a pair of pants, such as the pretzel links of Corollary~\ref{cor:pretzel-intro}.
\end{remark}

\subsection{Genus-one knots}\label{subsec:genus-one-knots}
For genus-one knots we need the uniqueness statement of Collin,
Hauswirth, Mazet, and Rosenberg in a fixed class.

\begin{lemma}[{\cite[Proposition~6]{CHMR2017}}]\label{lem:fuchsian-class}
Let $T\subset N$ be a properly embedded totally geodesic surface of
finite area. If a properly embedded minimal surface $\Sigma\subset N$
is properly isotopic to $T$, then $\Sigma=T$. In particular
$\Area(\Sigma)=2\pi|\chi(T)|$.
\end{lemma}

Indeed, the proper isotopy gives a homotopy of the two minimal
immersions, so the cited proposition identifies their images. The area
formula is Gauss--Bonnet on $T$.

\begin{proposition}\label{prop:genus-one-criterion}
Let $K$ be a null-homologous knot in $Y$ with hyperbolic complement $M$ and $g_Y(K)=1$. Then
\[
 \pi<\cA(Y,K)\le2\pi .
\]
Moreover, $\cA(Y,K)=2\pi$ if and only if the interior of every genus-one Seifert surface of $K$ is properly isotopic in $M$ to a totally geodesic surface. In this case, the global minimizers are exactly the totally geodesic surfaces of genus one in $\cS(Y,K)$, and every proper isotopy class of genus-one Seifert surfaces contains exactly one of them.
\end{proposition}

\begin{proof}
The bounds are Proposition~\ref{prop:genus-bound} with $g_0=1$. By the same proposition, every global minimizer $\Sigma_*$ is connected, of genus one, with one end, and its compactification is a genus-one Seifert surface.

Suppose that the interior of every genus-one Seifert surface is properly isotopic to a totally geodesic surface. Then $\Sigma_*$ is properly isotopic to a totally geodesic surface $T$, and Lemma~\ref{lem:fuchsian-class} gives $\Sigma_*=T$ and $\cA(Y,K)=\Area(T)=2\pi$.

Conversely, let $F$ be a genus-one Seifert surface whose interior is not properly isotopic to a totally geodesic surface. As in the proof of Proposition~\ref{prop:genus-bound}, $F\setminus K$ is incompressible and nonseparating, and it is isotopic to a least-area embedded minimal surface $S_F\in\cS(Y,K)$ \cite[Theorem~10]{CHMR2017}. By assumption $S_F$ is not totally geodesic, so Theorem~\ref{thm:ends}(a) and the Gauss equation give
\[
 \cA(Y,K)\le\Area(S_F)=2\pi-\frac12\int_{S_F}|B|^2\,dA<2\pi .
\]

Finally, suppose $\cA(Y,K)=2\pi$. A global minimizer has genus one and one end, hence area $2\pi|\chi(\Sigma_*)|$, so it is totally geodesic by Proposition~\ref{prop:area-euler}. Conversely, a totally geodesic surface of genus one in $\cS(Y,K)$ has area $2\pi=\cA(Y,K)$, so it is a global minimizer. Each proper isotopy class of genus-one Seifert surfaces contains a totally geodesic surface by hypothesis; its end has longitudinal degree one, so it lies in $\cS(Y,K)$ by Lemmas~\ref{lem:embedded-cusp-graph} and \ref{lem:graphical-compactification}. Two such surfaces in the same class coincide by Lemma~\ref{lem:fuchsian-class}.
\end{proof}

We now apply this criterion to the pretzel knots $K_p=P(p,p,p)$, with $p\ge3$ odd. Their standard diagram has three twist regions of $p$ crossings of the same sign. The standard pretzel surface $F_p$ consists of two disks joined by three bands with $p$ half-twists each. Since $p$ is odd, it is orientable, with Euler characteristic $2-3=-1$ and connected boundary, so it is a genus-one Seifert surface; we orient $K_p$ as its boundary.

\begin{proof}[Proof of Theorem~\ref{thm:pretzel-knot-intro}]
The standard diagram of $K_p$ is alternating, since all twist regions have the same sign, and it is connected and reduced. The argument in the proof of Corollary~\ref{cor:pretzel-intro}, which does not use the parity of the twist numbers, shows that it is prime as a diagram. By the Kauffman--Murasugi--Thistlethwaite theorem \cite{Kauffman1987,Murasugi1987,Thistlethwaite1987}, the crossing number of $K_p$ is $3p\ge9$. In particular $K_p$ is nontrivial, so $F_p$ gives $g(K_p)=1$, and the knots $K_p$ are pairwise distinct. By Menasco's theorem \cite{Menasco1984}, $K_p$ is prime, and it is hyperbolic unless it is a $(2,n)$-torus knot. The only $(2,n)$-torus knot of genus one is the trefoil, whose crossing number is three. Hence $\Sthree\setminus K_p$ is hyperbolic.

By Goda and Ishiwata \cite[Theorem~1.1 and Proposition~3.7(ii)]{GodaIshiwata2006}, $K_p$ has a unique incompressible Seifert surface up to ambient isotopy in the exterior, namely $F_p$. Adams et al.\ show that $\Sthree\setminus K_p$ contains a totally geodesic Seifert surface $T_p$ homeomorphic to a once-punctured torus \cite{AdamsEtAl2008}; see Remark~\ref{rem:pretzel-knot-rigidity}. A complete totally geodesic surface is $\pi_1$-injective, since its universal cover develops isometrically onto a plane in $\mathbb H^3$, so the compactification of $T_p$, oriented as a Seifert surface for $K_p$, is incompressible \cite{AdamsSchoenfeld2005}. It is therefore isotopic to $F_p$ in the exterior. Every genus-one Seifert surface of $K_p$ has minimum genus, hence is incompressible, and is also isotopic to $F_p$. Since the ends of these surfaces can be made vertical in the cusp by a proper isotopy, isotopies in the exterior give proper isotopies in $\Sthree\setminus K_p$. Thus the interior of every genus-one Seifert surface of $K_p$ is properly isotopic to $T_p$.

Proposition~\ref{prop:genus-one-criterion} now gives $\cA(\Sthree,K_p)=2\pi$, and shows that the global minimizers are the totally geodesic genus-one surfaces in $\cS(\Sthree,K_p)$, exactly one in each proper isotopy class of genus-one Seifert surfaces. There is only one such class, so $T_p$ is the unique global minimizer, and its compactification is isotopic to $F_p$.
\end{proof}

\begin{remark}\label{rem:pretzel-knot-rigidity}
(1) The surface $T_p$ of \cite{AdamsEtAl2008} comes from a symmetry. Place the two disks of $F_p$ horizontally, centered on a vertical axis $A$, with the three bands at angles $2\pi/3$ apart. The rotation of order three about $A$ preserves $K_p$ and $F_p$; the axis $A$ is disjoint from $K_p$ and meets $F_p$ at the centers of the two disks. After the rotation is realized by an isometry, $F_p$ covers with degree three a $2$-orbifold $S^2(3,3,\infty)$ in the quotient orbifold: a sphere with two cone points of order three, the images of the two centers, and one cusp. Its orbifold fundamental group is generated by two elliptic elements $x$, $y$ of order three whose product is parabolic. This orbifold is rigid, by a trace computation analogous to Lemma~\ref{lem:pants-group}. Lifting to $\mathrm{SL}(2,\mathbb C)$ with $\operatorname{tr}x=\operatorname{tr}y=1$, parabolicity gives $\operatorname{tr}(xy)=\pm2$, and the identity
\[
 \operatorname{tr}[x,y]=\operatorname{tr}^2x+\operatorname{tr}^2y+\operatorname{tr}^2(xy)
 -\operatorname{tr}x\,\operatorname{tr}y\,\operatorname{tr}(xy)-2
\]
gives $\operatorname{tr}[x,y]=2$ or $6$. The first value would make $x$ and $y$ share a fixed point, so the group would be elementary. In the second case all traces are real and the commutator is hyperbolic, so the group is conjugate into $\mathrm{SL}(2,\R)$: it is the $(3,3,\infty)$ triangle group, of coarea $2\pi/3$, and $T_p$ has area $3\cdot2\pi/3=2\pi$. In \cite{AdamsEtAl2008} the construction is carried out for $p=3$, and the case of general odd $p$ is stated to be analogous.

(2) The value $2\pi$ is the largest one allowed by Proposition~\ref{prop:genus-bound} for knots of genus one. A fibered genus-one knot has strictly smaller minimum by Proposition~\ref{prop:fibered-strict}, as the figure-eight example illustrates. In particular the knots $K_p$ are not fibered. It coincides with the value for the pretzel links of Corollary~\ref{cor:pretzel-intro}, and mirror images have the same value by Remark~\ref{rem:further-invariance}.

(3) Adams et al.\ also construct totally geodesic Seifert surfaces of higher genus, for instance in pretzel knots $P(p,\ldots,p)$ with an odd number of twist regions \cite{AdamsEtAl2008}. For such knots the totally geodesic surface has area $2\pi(2g_0-1)$, the upper bound of Proposition~\ref{prop:genus-bound}, but it need not be a global minimizer: a global minimizer could have larger genus (see Question~\ref{conj:genus}), or be a minimum-genus surface in a different isotopy class.
\end{remark}

\section{Questions about the area and the minimizing topology}\label{sec:questions}
We close with some questions suggested by the results above. The examples of Section~\ref{sec:pants} leave open the value of the invariant for fibered knots, and the relation between least area and least genus is unclear in higher genus.

\begin{question}\label{q:exact-area}
Can $\cA(\Sthree,4_1)$ be computed explicitly? More generally, can $\cA$ be computed for a fibered hyperbolic knot, or for an infinite family of hyperbolic knots of genus at least two?
\end{question}

For the figure-eight knot the minimum equals the least area of a punctured torus in the fiber class. Corollary~\ref{cor:figure-eight} gives $2\sqrt{3}\le\cA(\Sthree,4_1)<2\pi$. The lower bound uses the individual cusp geometry. A lower bound greater than $\pi$ and uniform over all hyperbolic knots would also be of interest. The figure-eight complement contains no properly embedded orientable totally geodesic surface of finite area \cite[Theorem~4.1]{AdamsSchoenfeld2005}, although it does contain an immersed totally geodesic thrice-punctured sphere \cite[Section~1]{LePalmer2023}. The area question for the punctured torus and the wider problem of the smallest area among properly embedded noncompact minimal surfaces both appear in \cite[Section~7]{CHMR2017}.

\begin{question}\label{q:many-pants}
Let $L$ be a hyperbolic link with $3k$ components, $k\ge3$, that bounds a Seifert surface consisting of $k$ disjoint pairs of pants. Is $\cA(Y,L)=2\pi k$?
\end{question}

For $k=1$ and $k=2$ the answer is affirmative (Theorems~\ref{thm:exact} and~\ref{thm:six-pants}), and Proposition~\ref{prop:pants-subadditive} gives the upper bound $2\pi k$ for every $k$, even without disjointness. By Remark~\ref{rem:six-pants}(1), a negative answer would require a global minimizer with a planar component, with four or five ends, whose area is less than $2\pi/3$ times its number of ends. Proposition~\ref{prop:area-euler} does not exclude such components, and a better lower bound for the area of stable minimal spheres with four or five punctures would settle the question.

\begin{question}\label{conj:genus}
Let $K\subset\Sthree$ be a hyperbolic knot. Does every globally least-area ideal Seifert surface for $K$ have genus $g(K)$?
\end{question}

Proposition~\ref{prop:genus-bound} answers the question affirmatively for genus-one knots, and Corollary~\ref{cor:genus-threshold} gives a sufficient geometric condition in higher genus. In general geometric settings least area does not force least genus: the examples of Almgren and Thurston \cite{AlmgrenThurston1977,Hubbard1980} show that a topological compression cannot be assumed to decrease area. Nor does the area identity alone settle the question. If $S_0$ is the least-area representative of a minimum-genus Seifert surface and $\Sigma_*$ has genus $g(K)+d$, set
\[
 I_0=\int_{S_0}|B|^2\,dA,\qquad
 I_*=\int_{\Sigma_*}|B|^2\,dA.
\]
The inequality $\Area(\Sigma_*)\le\Area(S_0)$ and \eqref{eq:area-identity} give
\begin{equation}\label{eq:curvature-gap}
 I_*-I_0\ge8\pi d.
\end{equation}
Thus an increase of genus could lower the area only if accompanied by a sufficiently large increase of the total squared second fundamental form, a possibility that our estimates do not exclude in general.

Two families of knots are natural test cases. If a minimum-genus Seifert surface is totally geodesic, as in the examples of \cite{AdamsSchoenfeld2005,AdamsEtAl2008}, then $I_0=0$ and its area $2\pi(2g_0-1)$ is the largest value allowed by Proposition~\ref{prop:genus-bound}; this leaves the most room for a surface of larger genus. In genus one there is no such room, since every global minimizer has minimum genus (Proposition~\ref{prop:genus-bound}); if every genus-one Seifert surface is isotopic to a totally geodesic one, these totally geodesic surfaces are exactly the global minimizers (Proposition~\ref{prop:genus-one-criterion}), as for the knots of Theorem~\ref{thm:pretzel-knot-intro}. Knots with incompressible Seifert surfaces of non-minimal genus, for example the nearly fibered knots in \cite{BakerManjarrez2024}, provide candidate competitors, each of which is isotopic to a least-area minimal surface by \cite[Theorem~10]{CHMR2017}.

For links, genus alone does not record the number of components, and $-\chi$ is the more suitable topological measure of complexity.

\begin{question}\label{q:euler-minimum}
For an oriented hyperbolic link with $[L]=0$, does some global area minimizer maximize Euler characteristic among all Seifert surfaces of the link? Under what hypotheses must every global minimizer do so?
\end{question}

Remark~\ref{rem:exact-gap} and Theorem~\ref{thm:six-pants} give an affirmative answer, for every global minimizer, when $L$ has three components and bounds a pair of pants, and when $L$ has six components and bounds two disjoint pairs of pants. For general $Y$, no relative homology class is fixed, either in this question or in our area problem, so the question differs from a comparison with the Thurston norm in a single class \cite{ThurstonNorm1986}; for links in $\Sthree$, by Proposition~\ref{prop:compatible-classes}, all Seifert competitors lie in one relative class.

\begin{question}\label{q:connected}
Which oriented hyperbolic links admit a connected global minimizer?
\end{question}

Example~\ref{ex:six-chain} shows that all global minimizers of a link can be disconnected, so the question is not vacuous. Propositions~\ref{prop:homology-connected} and~\ref{prop:tubes}, together with Corollary~\ref{cor:alexander}, settle some cases and isolate the attainment issue. When the connectedness criteria do not apply, our arguments leave the distribution of the ends among the components undetermined.

\begin{question}\label{q:geometry}
How is $\cA(Y,L)$ related to the hyperbolic volume, the geometry of the cusps, and the topology of minimum-complexity Seifert surfaces? Can one obtain effective bounds or approximation procedures from a geometric triangulation of the complement?
\end{question}

Lemma~\ref{lem:tail-area} gives one such estimate. If the slopes $\sigma_i$ of a minimizer are prescribed and the horocusps are pairwise disjoint, the sum of the lengths of the $\sigma_i$ on their base tori bounds $\cA(Y,L)$ from below. For a knot in an integral homology sphere the slope is the preferred longitude. It would be interesting to combine this estimate with geometric information from the complement of the cusps.

\section*{Acknowledgments and use of AI}

This work originated from discussions during the first author's visit to the
University of S\~ao Paulo (USP) and was further developed during his visit to
the Federal University of ABC (UFABC), as part of an ongoing research
collaboration spanning more than a year. The first author thanks both institutions for their warm
hospitality and for providing the opportunity to discuss this work in person.

The first author also thanks the Scuola Normale Superiore in Pisa for its
hospitality during his visit, and Luigi Ambrosio for helpful discussions
about this work.

P.~Piccione gratefully acknowledges partial support
from the National Natural Science Foundation of China
(NSFC, Grant No.~W2541005),
the Guangdong Provincial Key Laboratory
of Mathematical and Neural Dynamical Systems
(Grant No.~2024B1212010004),
and a Distinguished Visiting Professorship
at Great Bay University, China.

The authors used a large language model to assist with some mathematical arguments
and with the preparation and writing of the manuscript. The authors
take responsibility for the mathematical content and the final text.


\begin{thebibliography}{99}

\bibitem{Adams1985}
Colin C. Adams,
\emph{Thrice-punctured spheres in hyperbolic $3$-manifolds},
Transactions of the American Mathematical Society \textbf{287} (1985), no.~2, 645--656.

\bibitem{AdamsEtAl2008}
Colin Adams, Hanna Bennett, Christopher Davis, Michael Jennings, Jennifer Kloke, Nicholas Perry, and Eric Schoenfeld,
\emph{Totally geodesic Seifert surfaces in hyperbolic knot and link complements. II},
Journal of Differential Geometry \textbf{79} (2008), no.~1, 1--23.

\bibitem{AdamsSchoenfeld2005}
Colin Adams and Eric Schoenfeld,
\emph{Totally geodesic Seifert surfaces in hyperbolic knot and link complements. I},
Geometriae Dedicata \textbf{116} (2005), 237--247.

\bibitem{AlmgrenThurston1977}
Frederick J. Almgren, Jr. and William P. Thurston,
\emph{Examples of unknotted curves which bound only surfaces of high genus within their convex hulls},
Annals of Mathematics \textbf{105} (1977), no.~3, 527--538.

\bibitem{Anderson1982}
Michael T. Anderson,
\emph{Complete minimal varieties in hyperbolic space},
Inventiones Mathematicae \textbf{69} (1982), no.~3, 477--494.

\bibitem{BakerManjarrez2024}
Kenneth L. Baker and Fabiola Manjarrez-Guti\'errez,
\emph{Handle numbers of guts of sutured manifolds and nearly fibered knots},
Topology and its Applications \textbf{367} (2025), article~109316, \href{https://doi.org/10.1016/j.topol.2025.109316}{doi:10.1016/j.topol.2025.109316}.

\bibitem{BrockDunfield2017}
Jeffrey F. Brock and Nathan M. Dunfield,
\emph{Norms on the cohomology of hyperbolic $3$-manifolds},
Inventiones Mathematicae \textbf{210} (2017), no.~2, 531--558.

\bibitem{BurdeZieschang2003}
Gerhard Burde and Heiner Zieschang,
\emph{Knots},
2nd ed., de Gruyter Studies in Mathematics, vol.~5,
Walter de Gruyter, Berlin, 2003.

\bibitem{CHMR2017}
Pascal Collin, Laurent Hauswirth, Laurent Mazet, and Harold Rosenberg,
\emph{Minimal surfaces in finite volume noncompact hyperbolic $3$-manifolds},
Transactions of the American Mathematical Society \textbf{369} (2017), no.~6, 4293--4309.

\bibitem{CHMR2019}
Pascal Collin, Laurent Hauswirth, Laurent Mazet, and Harold Rosenberg,
\emph{Corrigendum to \lq\lq Minimal surfaces in finite volume noncompact hyperbolic $3$-manifolds\rq\rq},
Transactions of the American Mathematical Society \textbf{372} (2019), no.~10, 7521--7524.

\bibitem{CHR2018}
Pascal Collin, Laurent Hauswirth, and Harold Rosenberg,
\emph{Minimal surfaces in finite volume hyperbolic $3$-manifolds $N$ and in $M\times S^1$, $M$ a finite area hyperbolic surface},
American Journal of Mathematics \textbf{140} (2018), no.~4, 1075--1112.

\bibitem{Crowell1959}
Richard Crowell,
\emph{Genus of alternating link types},
Annals of Mathematics \textbf{69} (1959), no.~2, 258--275.

\bibitem{SnapPy}
Marc Culler, Nathan M. Dunfield, Matthias Goerner, and Jeffrey R. Weeks,
\emph{SnapPy, a computer program for studying the geometry and topology of $3$-manifolds},
available at \url{http://snappy.computop.org}.

\bibitem{Douglas1931}
Jesse Douglas,
\emph{Solution of the problem of Plateau},
Transactions of the American Mathematical Society \textbf{33} (1931), no.~1, 263--321.

\bibitem{DunfieldHirani2011}
Nathan M. Dunfield and Anil N. Hirani,
\emph{The least spanning area of a knot and the optimal bounding chain problem},
Proceedings of the Twenty-Seventh Annual Symposium on Computational Geometry,
SoCG '11, Association for Computing Machinery, New York, 2011, pp.~135--144.

\bibitem{Edmonds1984}
Allan L. Edmonds,
\emph{Least area Seifert surfaces and periodic knots},
Topology and its Applications \textbf{18} (1984), no.~2--3, 109--113.

\bibitem{Federer1969}
Herbert Federer,
\emph{Geometric measure theory},
Die Grundlehren der mathematischen Wissenschaften, vol.~153,
Springer-Verlag, New York, 1969.

\bibitem{Federer1970}
Herbert Federer,
\emph{The singular sets of area minimizing rectifiable currents with codimension one and of area minimizing flat chains modulo two with arbitrary codimension},
Bulletin of the American Mathematical Society \textbf{76} (1970), 767--771.

\bibitem{FedererFleming1960}
Herbert Federer and Wendell H. Fleming,
\emph{Normal and integral currents},
Annals of Mathematics \textbf{72} (1960), no.~3, 458--520.

\bibitem{FreedmanHassScott1983}
Michael Freedman, Joel Hass, and Peter Scott,
\emph{Least area incompressible surfaces in $3$-manifolds},
Inventiones Mathematicae \textbf{71} (1983), no.~3, 609--642.

\bibitem{GilbargTrudinger2001}
David Gilbarg and Neil S. Trudinger,
\emph{Elliptic partial differential equations of second order},
2nd ed., Classics in Mathematics, Springer-Verlag, Berlin, 2001.

\bibitem{GodaIshiwata2006}
Hiroshi Goda and Makiko Ishiwata,
\emph{A classification of Seifert surfaces for some pretzel links},
Kobe Journal of Mathematics \textbf{23} (2006), no.~1--2, 11--28.

\bibitem{GordonLuecke1989}
C. McA. Gordon and J. Luecke,
\emph{Knots are determined by their complements},
Journal of the American Mathematical Society \textbf{2} (1989), no.~2, 371--415.

\bibitem{Han2024}
Xiaolong Hans Han,
\emph{Harmonic forms, minimal surfaces, and norms on cohomology of hyperbolic $3$-manifolds},
International Mathematics Research Notices \textbf{2024} (2024), no.~1, 515--553.

\bibitem{HardtSimon1979}
Robert Hardt and Leon Simon,
\emph{Boundary regularity and embedded solutions for the oriented Plateau problem},
Annals of Mathematics \textbf{110} (1979), no.~3, 439--486.

\bibitem{HardtSimon1979Announcement}
Robert Hardt and Leon Simon,
\emph{Boundary regularity and embedded solutions for the oriented Plateau problem},
Bulletin of the American Mathematical Society (N.S.) \textbf{1} (1979), no.~1, 263--265.

\bibitem{Hass1988}
Joel Hass,
\emph{Surfaces minimizing area in their homology class and group actions on $3$-manifolds},
Mathematische Zeitschrift \textbf{199} (1988), no.~4, 501--509.

\bibitem{Hass1995}
Joel Hass,
\emph{Acylindrical surfaces in $3$-manifolds},
Michigan Mathematical Journal \textbf{42} (1995), no.~2, 357--365.

\bibitem{Hass2015}
Joel Hass,
\emph{Minimal fibrations of hyperbolic $3$-manifolds},
preprint, \href{https://arxiv.org/abs/1512.04145v1}{arXiv:1512.04145v1}, 2015,
especially Lemma~2.7; revised in 2025 as
\emph{Minimal and Quasi-Minimal Fibrations of Hyperbolic $3$-Manifolds}.

\bibitem{HassRubinsteinWang1999}
Joel Hass, J. Hyam Rubinstein, and Shicheng Wang,
\emph{Boundary slopes of immersed surfaces in $3$-manifolds},
Journal of Differential Geometry \textbf{52} (1999), no.~2, 303--325.

\bibitem{HassScott1988}
Joel Hass and Peter Scott,
\emph{The existence of least area surfaces in $3$-manifolds},
Transactions of the American Mathematical Society \textbf{310} (1988), no.~1, 87--114.

\bibitem{HirasawaHiuraSakuma2023}
Mikami Hirasawa, Ryota Hiura, and Makoto Sakuma,
\emph{Invariant Seifert surfaces for strongly invertible knots},
Essays in Geometry: Dedicated to Norbert A'Campo
(Athanase Papadopoulos, ed.),
IRMA Lectures in Mathematics and Theoretical Physics, vol.~34,
EMS Press, Berlin, 2023, pp.~325--350.

\bibitem{HowieEtAl2026}
Joshua A. Howie, Dionne Ibarra, Daniel V. Mathews, and Lecheng Su,
\emph{Lambda lengths in the figure eight knot complement},
in \emph{2024 MATRIX Annals, Part I}, MATRIX Book Series, vol.~7,
Springer, Cham, 2026, pp.~411--425,
\href{https://doi.org/10.1007/978-3-032-16202-1_18}{doi:10.1007/978-3-032-16202-1\_18}.

\bibitem{HuangWang2017}
Zheng Huang and Biao Wang,
\emph{Closed minimal surfaces in cusped hyperbolic three-manifolds},
Geometriae Dedicata \textbf{189} (2017), 17--37.

\bibitem{Hubbard1980}
John H. Hubbard,
\emph{On the convex hull genus of space curves},
Topology \textbf{19} (1980), 203--208.

\bibitem{Huber1957}
Alfred Huber,
\emph{On subharmonic functions and differential geometry in the large},
Commentarii Mathematici Helvetici \textbf{32} (1957/58), 13--72.

\bibitem{JohnsonPelayoWilson2014}
Jesse Johnson, Roberto Pelayo, and Robin Wilson,
\emph{The coarse geometry of the Kakimizu complex},
Algebraic \& Geometric Topology \textbf{14} (2014), no.~5, 2549--2560.

\bibitem{Katok1992}
Svetlana Katok,
\emph{Fuchsian groups},
Chicago Lectures in Mathematics, University of Chicago Press, Chicago, 1992.

\bibitem{Kauffman1987}
Louis H. Kauffman,
\emph{State models and the Jones polynomial},
Topology \textbf{26} (1987), no.~3, 395--407.

\bibitem{Kim2026}
Geunyoung Kim,
\emph{An algorithm for Seifert surfaces in $3$-manifolds via surgery presentations},
preprint, \href{https://arxiv.org/abs/2602.20441}{arXiv:2602.20441}, 2026.

\bibitem{KolpakovMartelli2013}
Alexander Kolpakov and Bruno Martelli,
\emph{Hyperbolic four-manifolds with one cusp},
Geometric and Functional Analysis \textbf{23} (2013), no.~6, 1903--1933.

\bibitem{LackenbyTsvietkova2026}
Marc Lackenby and Anastasiia Tsvietkova,
\emph{Polynomially many surfaces of fixed Euler characteristic in a hyperbolic $3$-manifold},
preprint, \href{https://arxiv.org/abs/2603.03716}{arXiv:2603.03716}, 2026.

\bibitem{LePalmer2023}
Khanh Le and Rebekah Palmer,
\emph{Geodesic surfaces in the complement of knots with small crossing number},
New York Journal of Mathematics \textbf{29} (2023), 363--401.

\bibitem{MatsuzakiTaniguchi1998}
Katsuhiko Matsuzaki and Masahiko Taniguchi,
\emph{Hyperbolic manifolds and Kleinian groups},
Oxford Mathematical Monographs, Oxford University Press, New York, 1998.

\bibitem{MazetRosenberg2017}
Laurent Mazet and Harold Rosenberg,
\emph{Minimal hypersurfaces of least area},
Journal of Differential Geometry \textbf{106} (2017), no.~2, 283--316.

\bibitem{MeeksYau1980}
William H. Meeks III and Shing-Tung Yau,
\emph{Topology of three-dimensional manifolds and the embedding problems in minimal surface theory},
Annals of Mathematics \textbf{112} (1980), no.~3, 441--484.

\bibitem{Menasco1984}
William Menasco,
\emph{Closed incompressible surfaces in alternating knot and link complements},
Topology \textbf{23} (1984), no.~1, 37--44.

\bibitem{Mostow1973}
G. D. Mostow,
\emph{Strong rigidity of locally symmetric spaces},
Annals of Mathematics Studies, vol.~78,
Princeton University Press, Princeton, NJ, 1973.

\bibitem{Murasugi1958}
Kunio Murasugi,
\emph{On the genus of the alternating knot. I, II},
Journal of the Mathematical Society of Japan \textbf{10} (1958), 94--105 and 235--248.

\bibitem{Murasugi1987}
Kunio Murasugi,
\emph{Jones polynomials and classical conjectures in knot theory},
Topology \textbf{26} (1987), no.~2, 187--194.

\bibitem{Myers1993}
Robert Myers,
\emph{Excellent $1$-manifolds in compact $3$-manifolds},
Topology and its Applications \textbf{49} (1993), no.~2, 115--127.

\bibitem{Prasad1973}
Gopal Prasad,
\emph{Strong rigidity of $\mathbb Q$-rank $1$ lattices},
Inventiones Mathematicae \textbf{21} (1973), no.~4, 255--286.

\bibitem{Rado1930}
Tibor Rad\'o,
\emph{On Plateau's problem},
Annals of Mathematics \textbf{31} (1930), no.~3, 457--469.

\bibitem{Rolfsen1976}
Dale Rolfsen,
\emph{Knots and links},
Mathematics Lecture Series, vol.~7, Publish or Perish, Berkeley, CA, 1976.

\bibitem{Ruberman1987}
Daniel Ruberman,
\emph{Mutation and volumes of knots in $S^3$},
Inventiones Mathematicae \textbf{90} (1987), no.~1, 189--215.

\bibitem{SchoenYau1979}
Richard Schoen and Shing-Tung Yau,
\emph{Existence of incompressible minimal surfaces and the topology of three dimensional manifolds with non-negative scalar curvature},
Annals of Mathematics \textbf{110} (1979), no.~1, 127--142.

\bibitem{Schultens2010}
Jennifer Schultens,
\emph{The Kakimizu complex is simply connected},
Journal of Topology \textbf{3} (2010), no.~4, 883--900,
with an appendix by Michael Kapovich.

\bibitem{Seifert1935}
Herbert Seifert,
\emph{\"Uber das Geschlecht von Knoten},
Mathematische Annalen \textbf{110} (1935), no.~1, 571--592.

\bibitem{Simon1983}
Leon Simon,
\emph{Lectures on geometric measure theory},
Proceedings of the Centre for Mathematical Analysis, Australian National University, vol.~3,
Australian National University, Canberra, 1983.

\bibitem{Simon2018}
Leon Simon,
\emph{Introduction to geometric measure theory},
lecture notes, Stanford University, 2018.

\bibitem{Stallings1978}
John R. Stallings,
\emph{Constructions of fibred knots and links},
in: Algebraic and Geometric Topology (Stanford, 1976), Part~2,
Proceedings of Symposia in Pure Mathematics, vol.~32, American Mathematical Society, Providence, RI, 1978, pp.~55--60.

\bibitem{Thistlethwaite1987}
Morwen B. Thistlethwaite,
\emph{A spanning tree expansion of the Jones polynomial},
Topology \textbf{26} (1987), no.~3, 297--309.

\bibitem{ThurstonNotes}
William P. Thurston,
\emph{The geometry and topology of three-manifolds},
lecture notes, Princeton University, 1980; electronic edition, 2002.

\bibitem{Thurston1982}
William P. Thurston,
\emph{Three dimensional manifolds, Kleinian groups and hyperbolic geometry},
Bulletin of the American Mathematical Society (N.S.) \textbf{6} (1982), no.~3, 357--381.

\bibitem{ThurstonNorm1986}
William P. Thurston,
\emph{A norm for the homology of $3$-manifolds},
Memoirs of the American Mathematical Society \textbf{59} (1986), no.~339, 99--130.

\bibitem{Uhlenbeck1983}
Karen K. Uhlenbeck,
\emph{Closed minimal surfaces in hyperbolic $3$-manifolds},
in: Seminar on Minimal Submanifolds, Annals of Mathematics Studies, vol.~103,
Princeton University Press, Princeton, NJ, 1983, pp.~147--168.

\bibitem{Zhou2022}
Chen Zhou,
\emph{A new proof of Huber's theorem on differential geometry in the large},
Geometriae Dedicata \textbf{217} (2023), article~48, \href{https://doi.org/10.1007/s10711-023-00769-z}{doi:10.1007/s10711-023-00769-z}.

\end{thebibliography}
\end{document}